\documentclass{amsart}

\usepackage{lmodern}
\usepackage{microtype}
\usepackage{amssymb,mathtools}
\usepackage{booktabs}
\usepackage[hidelinks]{hyperref}
\hypersetup{pdftitle={Global existence and null-component decay for quasilinear massless Dirac systems under projected null conditions},pdfauthor={Xuefeng Feng, Yunlong Zang}}
\allowdisplaybreaks[2]
\newcommand{\R}{\mathbb R}
\newcommand{\C}{\mathbb C}
\newcommand{\id}{I}

\newcommand{\Z}{\mathcal Z}
\newcommand{\QQ}{\mathcal Q}
\newcommand{\im}{\operatorname{im}}
\newcommand{\Ree}{\operatorname{Re}}
\newcommand{\Herm}{\operatorname{Herm}}
\newcommand{\norm}[1]{\lVert#1\rVert}

\newcommand{\ang}[1]{\langle#1\rangle}
\newcommand{\tang}{\overline{\partial}}
\newcommand{\D}{D_0}
\newcommand{\dx}{\,dx}
\newcommand{\dt}{\,dt}

\numberwithin{equation}{section}
\theoremstyle{plain}
\newtheorem{theorem}{Theorem}[section]
\newtheorem{lemma}[theorem]{Lemma}
\newtheorem{proposition}[theorem]{Proposition}
\newtheorem{corollary}[theorem]{Corollary}

\begin{document}

\title[Quasilinear massless Dirac systems]{Global existence and null-component decay for quasilinear massless Dirac systems under projected null conditions}

\author{Xuefeng Feng}
\address{Fudan Center for Mathematics and Interdisciplinary Study, Fudan University, Shanghai {\rm 200433}, China}
\address{Shanghai Institute for Mathematics and Interdisciplinary Sciences (SIMIS), Shanghai {\rm 200433}, China}
\email{fengxuefeng@simis.cn}

\author[Yunlong Zang]{Yunlong Zang\textsuperscript{*}}
\address{School of Mathematics, Yangzhou University, Yangzhou {\rm 225002}, China}
\email{zangyunlong12@mails.ucas.ac.cn}

\thanks{\textsuperscript{*}Corresponding author.}

\begin{abstract}
We establish small-data global existence for genuinely quasilinear 
massless Dirac systems with quadratic interactions in three space 
dimensions and cubic interactions for two-component spinors in two space dimensions. 
A projected spinorial null condition permits nonzero incoming outputs from outgoing inputs. 
Using spinorial vector fields and a variable-coefficient ghost-weight identity, 
we obtain uniform highest-order energy bounds and integrated incoming flux bounds without derivative loss. 
The incoming component gains additional decay relative to the full spinor, with a further gain for compactly supported data. 
For compactly supported data in three dimensions, we derive the leading outgoing and subleading incoming profiles on fixed retarded-time strips. 
We identify a nonzero contribution of the principal part to the incoming profile for an explicit model. 
Both decay orders are attained for suitable small data. We construct systems with state-dependent characteristic speeds, 
show that the admissible three-dimensional Hermitian linear principal jets form a 328-dimensional real vector space, 
and extend the three-dimensional results to smooth and suitably symmetrizable perturbations with the same quadratic jet.
We also show that the three-dimensional principal condition
can be tested in twelve explicit rational directions and that
twelve is the minimal number of fixed directions required.
\end{abstract}

\maketitle

\section{Introduction}\label{sec:introduction}\label{sec:main}

We study small-data global existence and asymptotic behavior for massless
Dirac systems in which the principal matrices depend directly on the
evolving spinor. In three space dimensions we consider quadratic
interactions, while in two space dimensions we consider cubic
interactions, counting a derivative of the spinor as one factor.
These are borderline degrees for the energy method: the ordinary
pointwise decay of a localized free spinor near the light cone is
\(t^{-(n-1)/2}\), where \(n\) is the number of space dimensions.
By exploiting polarization cancellation in the full quasilinear current,
we prove uniform highest-order energy and integrated incoming-flux bounds
without loss of derivatives, and obtain improved incoming decay. For
compact data in three dimensions we also determine the first outgoing and
incoming radiation profiles, including the contribution of the principal
perturbation.

The classical null condition of Klainerman and Christodoulou~\cite{KlainermanNull,Christodoulou} is a fundamental mechanism
for small-data global existence of nonlinear wave equations
in three dimensions. In the spinorial setting a null covector
selects a polarization subspace, so cancellation can occur in a
pairing as well as in the entire nonlinear output. Our term
\emph{projected null condition} refers to this algebraic projection
and is not a synonym for the weak null condition of Lindblad and
Rodnianski~\cite{LindbladRodnianski}, which is defined through a
reduced asymptotic system for wave equations.

The conformal study of gauge and spinor equations by
Choquet-Bruhat and Christodoulou~\cite{ChoquetBruhatChristodoulou}
and the weighted-energy work of Tzvetkov~\cite{Tzvetkov} are early
small-data results. In the Dirac--Klein--Gordon system,
D'Ancona, Foschi and Selberg~\cite{DAnconaFoschiSelberg} identified
a spinorial null structure visible after duality and used it in
bilinear spacetime estimates. More recently, Li~\cite{LiDivCurl}
derived frequency-localized bilinear estimates for free spinors
from a physical-space div--curl structure for directional charges.
These works illustrate the importance of spinor polarizations in
multilinear interactions. Our estimates use a related polarization
principle to address the nonlinear highest-order energy with
changing principal matrices.

For three-dimensional massless Dirac equations with quadratic
algebraic nonlinearities, Katayama and Kubo~\cite{KatayamaKubo}
impose a spinorial null condition that makes the entire quadratic
output vanish on outgoing pairs. Scalar and pseudoscalar Dirac
bilinears satisfy this condition. Li and Zang~\cite{LiZangJDE,LiZangIMRN} developed an intrinsic spinorial
vector-field approach and established sharp decay and peeling,
with applications to critical-degree semilinear models.
Zhang~\cite{ZhangQuadratic} proved global existence, decay and
scattering for specified quadratic models in two and three
dimensions. Dong, Li and Zhao~\cite{DongLiZhao} used weighted Dirac currents
to study cubic equations with dispersed data that can be large in \(L^2\).
Section~3 of their preprint also treats a quadratic model in three dimensions. In these semilinear equations the principal
matrices are fixed.

A complementary Fourier-analytic theory establishes global
well-posedness and scattering at critical regularity for cubic
semilinear Dirac problems: see Bejenaru and Herr~\cite{BejenaruHerr3,BejenaruHerr2} for massive equations,
Bournaveas and Candy~\cite{BournaveasCandy} for the massless equation,
and Candy and Herr~\cite{CandyHerr} for a treatment including massless
and nonrelativistic limits. In two dimensions Dong and Li~\cite{DongLi2D} derive mass-uniform existence, decay and scattering
for the Soler model, while Zhang~\cite{ZhangNoncompact} treats
general semilinear cubic sources with noncompact data and proves
scattering for particular sources. The present results address a
different problem: borderline derivative nonlinearities with
spinor-dependent principal matrices. They neither improve critical
regularity thresholds nor establish semilinear scattering in a
larger class.

Let \(n\in\{2,3\}\) denote the number of space dimensions. For
\(n=3\) we use four-component spinors and Dirac matrices
\(\gamma^\mu\) with signature \((+---)\). Set
\(\alpha^j=\gamma^0\gamma^j\), \(\beta=\gamma^0\), and
\(\gamma^5=i\gamma^0\gamma^1\gamma^2\gamma^3\).
For \(n=2\) we use two-component spinors in \(\C^2\) and the
standard irreducible Pauli representation
\[
 \alpha^1=\sigma_1=\begin{pmatrix}0&1\\1&0\end{pmatrix},\qquad
 \alpha^2=\sigma_2=\begin{pmatrix}0&-i\\i&0\end{pmatrix},\qquad
 \beta=\sigma_3=\begin{pmatrix}1&0\\0&-1\end{pmatrix}.
\]
The covariant matrices in this case are \(\gamma^0=\beta\) and
\(\gamma^j=\beta\alpha^j\) for \(j=1,2\), with signature \((+--)\).
An irreducible representation of a Hermitian Clifford pair in two space dimensions
has complex dimension two: if \(v\) is a unit \(+1\) eigenvector of
\(\alpha^1\), then \(v,\alpha^2v\) span a two-dimensional invariant
subspace, by anticommutation. Here we work with the standard
irreducible system rather than its higher-dimensional direct sums.
The superscript \(*\) denotes conjugate transpose, the Hermitian product is \(u^*v\), and \(\Herm(m)\)
is the real vector space of Hermitian \(m\times m\) matrices.
The norms on spinors and derivative arrays are Euclidean and the
matrix norm is the induced operator norm. Let \(I\) denote \(I_4\)
for \(n=3\) and \(I_2\) for \(n=2\). In both dimensions,
\[
 (\alpha^j)^*=\alpha^j,\qquad
 \{\alpha^j,\alpha^k\}=2\delta_{jk}I.
\]
\(\beta^*=\beta\), \(\{\alpha^j,\beta\}=0\),
and \(\beta^2=I\).
We set \(\Gamma^0=I\), \(\Gamma^j=\alpha^j\), and
\(\D=\Gamma^\mu\partial_\mu\). Greek indices range from \(0\) to
\(n\), spatial indices from \(1\) to \(n\), and
\(\partial_0=\partial_t\); repeated indices are summed.

For \(\omega\in\mathbb S^{n-1}\) define
\begin{equation}\label{eq:projs}
 P_\pm(\omega)=\tfrac12(I\pm\alpha\cdot\omega).
\end{equation}
Since \((\alpha\cdot\omega)^2=I\), these are orthogonal
projections. They have equal rank: if \(\eta\) is a unit vector
orthogonal to \(\omega\), the invertible matrix \(\alpha\cdot\eta\)
exchanges their two ranges. In particular,
\(\operatorname{rank}P_\pm=2\) in dimension three and
\(\operatorname{rank}P_\pm=1\) in dimension two.
At the real null covector
\(\xi=(1,-\omega)\), the free symbol
\(g(\xi)=\Gamma^\mu\xi_\mu\) is \(2P_-(\omega)\).
The outgoing subspace is \(\ker g(\xi)=\im P_+(\omega)\),
and the incoming subspace is \(\im g(\xi)=\im P_-(\omega)\).
We call \(P_-\psi\) the incoming or good component.

In three space dimensions, consider
\begin{equation}\label{eq:system}
 A^\mu(\psi)\partial_\mu\psi=F(\psi,\psi),\qquad
 A^\mu(z)=\Gamma^\mu-B^\mu(z),\qquad \psi(0,x)=f(x).
\end{equation}
Here \(x\in\R^3\), \(\psi\in\C^4\), \(B^\mu\colon\C^4\to\Herm(4)\) is real-linear and
\(F\colon\C^4\times\C^4\to\C^4\) is real-bilinear.
For \(\omega\in\mathbb S^2\) let
\(H_\omega(z)=B^0(z)-\omega_jB^j(z)\).
Our three-dimensional assumption is that for every such \(\omega\)
and all \(u,v\in\im P_+(\omega)\),
\begin{equation}\label{eq:null}
 P_+(\omega)H_\omega(u)v=0,\qquad P_+(\omega)F(u,v)=0.
\end{equation}
In terms of the derivative symbol \(b(\xi;u)v=\xi_\mu B^\mu(u)v\),
the two conditions are equivalent to
\[
 b(\xi;u)v,\ F(u,v)\in\im g(\xi)
      \qquad(u,v\in\ker g(\xi))
\]
for every nonzero real null covector \(\xi\), by homogeneity.
Only \(F(z,z)\) appears in the equation, so we take the
symmetric real-bilinear representative of \(F\).
For this representative it suffices to verify
\(P_+F(u,u)=0\) for all outgoing \(u\), by real polarization.

In two space dimensions, the cubic system is
\begin{equation}\label{eq:twopde}
 A^\mu(\psi)\partial_\mu\psi=F_3(\psi,\psi,\psi),\qquad
 A^\mu(z)=\Gamma^\mu-B_2^\mu(z,z),\qquad \psi(0,x)=f(x).
\end{equation}
Here \(x\in\R^2\), \(\psi\in\C^2\), and the maps
\(B_2^\mu\colon(\C^2)^2\to\Herm(2)\) and
\(F_3\colon(\C^2)^3\to\C^2\) are respectively real-bilinear
and real-trilinear.
Since only coincident arguments appear in the system, we take
\(B_2^\mu\) symmetric and \(F_3\) fully symmetric under real
multilinear polarization. Set
\(H_{2,\omega}(u_1,u_2)=B_2^0(u_1,u_2)-\omega_jB_2^j(u_1,u_2)\).
The two-dimensional projected condition is, for every
\(\omega\in\mathbb S^1\),
\begin{equation}\label{eq:twonull}
 \begin{gathered}
 P_+H_{2,\omega}(u_1,u_2)v=0,\qquad P_+F_3(u_1,u_2,v)=0,\\
 u_1,u_2,v\in\im P_+(\omega).
 \end{gathered}
\end{equation}
Equivalently, for the symbol
\(b_2(\xi;u_1,u_2)v=\xi_\mu B_2^\mu(u_1,u_2)v\),
the outputs of \(b_2\) and \(F_3\) lie in \(\im g(\xi)\)
whenever all spinor inputs are in \(\ker g(\xi)\), for every
nonzero real null covector.
For the principal symbol it suffices to require
\(P_+H_{2,\omega}(u,u)P_+=0\) for every outgoing \(u\);
polarizing the two coefficient arguments gives the full identity.
Likewise \(P_+F_3(u,u,u)=0\) on outgoing states implies the
multilinear source identity by real polarization.

For small states, the time matrices in \eqref{eq:system} and
\eqref{eq:twopde} are positive definite. The respective null conditions
\eqref{eq:null} and \eqref{eq:twonull} are equivalent to vanishing
of the energy pairing of each nonlinear symbol with every outgoing
test spinor when all its spinor inputs are outgoing. In particular,
on outgoing coefficient arguments the Hermitian normal derivative
coefficient \(H_\omega\) or \(H_{2,\omega}\) has zero compression
\(P_+HP_+\). This compression can be tested by \(v^*Hv=0\)
for every outgoing \(v\) independently of the coefficient arguments,
using complex polarization in the test variable. Testing only the
diagonal pairing with all arguments equal is not the hypothesis used
in the differentiated equations.

We refer to the stronger requirement that the entire nonlinear
output vanish on all-outgoing inputs as the \emph{full-output
spinorial null condition}. It implies our projected condition,
but the latter permits a nonzero incoming output. Such outputs
are central to the subleading radiation in three dimensions.
Neither exact Lorentz invariance of the nonlinear system nor any
additional cancellation on mixed polarizations is assumed.
\ref{sec:algebra-examples} gives general constructions
satisfying these conditions and examples showing that 
the projected condition is strictly weaker than the full-output condition.

We now give the precise global existence and asymptotic results.

Fix an integer \(N\ge10\) and \(0<\delta<1/2\).
For both dimensions let \(r=|x|\) and \(\omega=x/r\) for \(r>0\).
Write
\[
 p=1+t+r,\qquad q=t-r,\qquad Q=1+|q|,\qquad
 w=Q^{-(1+\delta)/2}.
\]
For a scalar or vector \(y\), write \(\ang{y}=(1+|y|^2)^{1/2}\).
Let \(\|\cdot\|_2\) denote the spatial \(L^2\) norm
in the relevant dimension. The vector fields
in \(\Z\) consist of translations, the scaling
\(S=t\partial_t+x\cdot\nabla\), and the spinorial rotations
and boosts
\begin{equation}\label{eq:fields}
 \widehat\Omega_{jk}=x_j\partial_k-x_k\partial_j+\tfrac12\alpha^j\alpha^k
 \quad(j<k),\qquad
 \widehat L_j=t\partial_j+x_j\partial_t-\tfrac12\alpha^j .
\end{equation}
An index \(I\) is an ordered word in \(\Z\), of length \(|I|\);
\(Z^I\) is the corresponding composition in that order.
Set \(U_I=Z^I\psi\) and \(U_\varnothing=\psi\).
We use \(\partial U_I\) for the array of its time and space
derivatives. In pointwise bounds at \(x=0\) the polarization may
be evaluated in any unit direction.

For Schwartz initial data in either dimension, set
\begin{equation}\label{eq:data}
 \varepsilon=\sum_{|a|\le N}\|\ang{x}^{|a|}\partial_x^a f\|_2 .
\end{equation}
Throughout, smallness thresholds and implicit constants may depend
on \(N,\delta\) and the fixed coefficient maps.
For compact data and fixed cone strips,
constants may also depend on the support radius \(R\) and strip width \(L\).

For the three-dimensional problem, we first establish global existence,
uniform energy and incoming flux bounds, and pointwise decay.

\begin{theorem}\label{thm:main}
Suppose \eqref{eq:null} holds. There exist \(\varepsilon_0>0\) and
\(C<\infty\) depending only on \(N,\delta,B,F\) such that every
Schwartz datum \(f\) with \(\varepsilon\le\varepsilon_0\) in
\eqref{eq:data} gives a smooth solution of \eqref{eq:system} for all forward times, with
\(A^0(\psi)\ge\id/2\). The solution is unique in the local \(H^N\) class in
the state neighborhood where the time matrix is positive. It satisfies the
following estimates.
\begin{align}
 &\sup_{t\ge0}\sum_{|I|\le N}\|U_I(t)\|_2^2
       \le C\varepsilon^2,\label{eq:energy}\\
 &\sum_{|I|\le N}\int_0^\infty\!\!\int_{\R^3}w^2|P_-U_I|^2\dx\dt
       \le C\varepsilon^2,\label{eq:flux}\\
 &\begin{aligned}
 |U_I|&\le C\varepsilon p^{-1}Q^{-1/2} &&(|I|\le N-2),\\
 |\partial U_I|&\le C\varepsilon p^{-1}Q^{-3/2} &&(|I|\le N-3),\\
 |P_-U_I|&\le C\varepsilon p^{-3/2} &&(|I|\le N-4).
 \end{aligned}\label{eq:decay}
\end{align}
In the last inequality the projection at \(x=0\) may be taken in any direction.
\end{theorem}

\begin{theorem}\label{thm:compact}
Under the hypotheses of Theorem~\ref{thm:main}, suppose in addition that \(f\) is supported in \(\{r\le R\}\) for some \(R>0\). Then
\(\operatorname{supp}\psi(t)\subset\{r\le t+R\}\).
For each fixed \(0\le L<\infty\), \(|I|\le N-4\), and \(t\ge0\),
the following bound holds.
\begin{equation}\label{eq:compact}
 \sup_{|t-r|\le L}|P_-(\omega)U_I(t,x)|
       \le C_{R,L}\varepsilon(1+t)^{-2}.
\end{equation}
Here \(\omega=x/r\) for \(r>0\). At \(r=0\), any unit vector can be used
for \(\omega\) in the projection.
\end{theorem}

The corresponding cubic problem in two dimensions has the following result.

\begin{theorem}\label{thm:two}
Suppose \eqref{eq:twonull} holds and let \(f\in\mathcal S(\R^2;\C^2)\). Assume that the quantity
\(\varepsilon\) in \eqref{eq:data}, computed with norms on \(\R^2\), is
sufficiently small. Then \eqref{eq:twopde} has a smooth solution for all
forward times with \(A^0(\psi)\ge I_2/2\).
The solution is unique in the local \(H^N\) class where the time matrix
is positive. The bounds
\eqref{eq:energy}--\eqref{eq:flux} hold with \(\R^3\) replaced by \(\R^2\).

The pointwise bounds are
\begin{align}
 |U_I|&\lesssim\varepsilon p^{-1/2}Q^{-1/2} &&(|I|\le N-2),\label{eq:twofull}\\
 |\partial U_I|&\lesssim\varepsilon p^{-1/2}Q^{-3/2} &&(|I|\le N-3),\label{eq:twoder}\\
 |P_-U_I|&\lesssim\varepsilon p^{-1} &&(|I|\le N-4).\label{eq:twopeel}
\end{align}
For data supported in \(\{r\le R\}\) with \(R>0\), the support at time \(t\)
lies in \(\{r\le t+R\}\). Fix \(0\le L<\infty\) and \(|I|\le N-4\). On
\(|t-r|\le L\), the bound for \(P_-U_I\) improves to
\(C_{R,L}\varepsilon(1+t)^{-3/2}\). The constants may depend on \(N,\delta,B_2,F_3\).
The strip constant may also depend on \(R,L\).
\end{theorem}

In both dimensions the global energy remains bounded at the original
highest commutation order, and the weighted incoming flux is integrable.
No compact-support hypothesis is needed for these global estimates.
On fixed cone strips the incoming component decays by an additional
half power compared with the full spinor. For compact data it gains
another half power, reaching \(O(t^{-2})\) in three dimensions and
\(O(t^{-3/2})\) in two. The support is contained in the free cone even
for systems with state-dependent frozen characteristic speeds.

For compactly supported data in three dimensions, we can identify the leading orders
of both polarizations. Write \(\nabla^{\mathbb S^2}_j\) for
differentiation in the tangential direction \(e_j-\omega_j\omega\)
on the sphere.

\begin{corollary}\label{cor:profiles}
For compactly supported data as in Theorem~\ref{thm:compact}, there is
a locally \(C^1\) outgoing profile \(a(q,\omega)=P_+(\omega)a(q,\omega)\)
with \(a=0\) for \(q<-R\). For each fixed \(L>0\), the outgoing field multiplied by \(r\) converges
to \(a\) on \([-L,L]\times\mathbb S^2\), with the bound
\begin{equation}\label{eq:out-profile}
 \left\|
rP_+(\omega)\psi(r+q,r\omega)-a(q,\omega)
\right\|_{C^1([-L,L]\times\mathbb S^2)}
\le C_{R,L}\varepsilon r^{-1}.
\end{equation}
The estimate holds for sufficiently large \(r\) with \(R,L\)
fixed. The \(C^1\) norm includes the function and its first
derivatives in \(q\) and on the sphere. On the same strip,
\(r^2P_-\psi\) converges uniformly to an incoming profile \(d\).
The error estimate and the formula for \(d\) are
\begin{gather}
 r^2 P_-(\omega)\psi(r+q,r\omega)=d(q,\omega)
                      +O_{R,L}(\varepsilon r^{-1}),\label{eq:in-profile}\\
 \begin{aligned}
 d(q,\omega)&=\frac12\int_{-R}^q
 P_-(\omega)\Bigl(-\alpha^j\nabla^{\mathbb S^2}_j a\\
 &\qquad{}+H_\omega(a)\partial_\sigma a+F(a,a)\Bigr)(\sigma,\omega)
                 \,d\sigma,\quad q\ge -R .
 \end{aligned}\label{eq:in-integral}
\end{gather}
Set \(d=0\) for \(q<-R\). The formula makes \(d\) continuous,
with \(d=P_-(\omega)d\).
\end{corollary}

The term \(H_\omega(a)\partial_\sigma a\) in \eqref{eq:in-integral}
is the contribution of the quadratic principal jet. It vanishes
under full-output derivative cancellation, since both arguments are
outgoing, but not necessarily under \eqref{eq:null}. Thus the
projected condition allows a specifically quasilinear contribution
to the subleading incoming radiation. The next result shows that
both profile orders and this contribution can be attained.

\begin{corollary}\label{cor:sharp}
For the three-dimensional model \eqref{eq:model}, constructed in \ref{sec:explicit-models}, there are arbitrarily small smooth compactly
supported data for which both \(a(q_0,\omega_0)\) and \(d(q_0,\omega_0)\)
are nonzero at a common point. Along this ray the orders \(r^{-1}\)
for the outgoing component and \(r^{-2}\) for the incoming component
are attained. The data can be chosen as \(f_\rho=\rho f_1\), where \(f_1\) is fixed
and \(\rho>0\) is small. Subtract the angular term evaluated at the
outgoing profile of the nonlinear solution from its incoming profile.
The difference has a nonzero term at order \(\rho^2\) at the chosen point.
\end{corollary}

\ref{sec:algebra-examples} checks the projected condition for
classical semilinear null forms and for polynomial sources
that we compare with the semilinear systems in~\cite{YangZang}. It also gives examples in both
dimensions with nonzero incoming output. In three dimensions, Theorem~\ref{thm:classification}
classifies the admissible Hermitian linear principal jets as
a \(328\)-dimensional real space, the sum of a factorized class
and a congruence class. Corollary~\ref{cor:twelve} gives a test
for the principal condition in twelve rational directions and proves
that this number is minimal. Proposition~\ref{prop:velocity-first-variation}
characterizes the principal condition by the vanishing of first
variations at the zero state of a frozen characteristic branch in
its own polarized state directions. This does not require the
characteristic speeds to be independent of the state. The
constructions and the sharpness example are deferred to the
appendices; the main global estimates do not require the classification.
Theorem~\ref{thm:smooth} and Corollary~\ref{cor:symmetrizable}
extend the three-dimensional conclusions, including the two profiles,
to smooth and suitably symmetrizable systems with the same quadratic
jet. We do not assert a two-profile result in dimension two.

Yang and Zang~\cite{YangZang} prove small-data global existence
and pointwise decay for semilinear Dirac equations with quadratic
terms in three dimensions and cubic terms in two dimensions. The ordinary and incoming
decay scales displayed in our results agree with those of the
corresponding semilinear peeling theory. Our comparison with~\cite{YangZang} concerns polynomial sources
only. It does not cover nonsmooth sources or results at lower regularity.

Our condition is strictly weaker than full-output spinorial
cancellation: an all-outgoing interaction may generate a
nonzero incoming output. More importantly, it is imposed not
only on algebraic sources but also on the derivative symbol of a
genuinely quasilinear symmetric hyperbolic system. A derivative
interaction at top order cannot simply be treated as a
semilinear source. The compressed principal symbol must control
the differentiated coefficient, the divergence in the current,
and the correction to its null flux. The proof shows that one
projected condition suffices for these different terms.
Proposition~\ref{prop:velocity-first-variation} gives a multiple-root
analogue of linear degeneracy~\cite{Lax}. It concerns the slopes at
the zero state along the corresponding polarization spaces.
It makes no assertion about linear degeneracy at nearby states.

Jia and Li~\cite{JiaLi} establish a local nonlinear isomorphism
between weighted initial-data and radiation-field spaces for
semilinear scalar and pseudoscalar spinor null forms.
Their energy estimate in Section~1.2 already gives uniform commuted
\(L^2_x\) energies and a weighted \(P_-\) spacetime flux in the
fixed-principal-part setting. We extend this kind of control to
spinor-dependent Hermitian principal matrices and allow an
incoming output even when all inputs are outgoing. On bounded
retarded-time strips the subleading incoming radiation profile
exhibits the principal-jet contribution
\(H_\omega(a)\partial_q a\), which is absent in the fixed-principal
semilinear setting. A global radiation-field isomorphism of the
type proved in~\cite{JiaLi} is not claimed.

Baskin, Booth and Gell-Redman~\cite{BaskinBoothGellRedman}
analyze asymptotic behavior at null and timelike infinity for the
massless Dirac--Coulomb equation with an external potential.
In a different quasilinear setting, Chen~\cite{Chen} proves
nonlinear stability of Minkowski spacetime for the massless
Einstein--Dirac problem by exploiting the coupled geometric
equations. Hong~\cite{HongMinkowski,HongSchwarzschild} has recently
developed coupled tensorial wave--Dirac energy hierarchies near
Minkowski spacetime and on Schwarzschild, including a Maxwell--Dirac
application on the latter background. In contrast to a prescribed
potential or an independently evolving geometry, our principal
matrices depend directly and algebraically on the spinor.

The principal difficulty is to control the state-dependent derivative
terms at top order. We combine spinorial vector fields and the
Klainerman--Sobolev inequality~\cite{LiZangJDE,LiZangIMRN,Klainerman}
with a ghost-weight energy identity adapted to the full
variable-coefficient Dirac current. The method draws on Alinhac's
ghost weight~\cite{Alinhac} and the Dirac current estimates in~\cite{DongLiZhao,JiaLi}, but keeps the entire highest-order
differentiated principal term on the symmetric hyperbolic left-hand side.

The proof uses three features of the projected condition. First,
the transformation laws for the kernel and range of the free symbol
show that the projected condition is preserved under commutation.
Second, after decomposing the normal derivative interactions using
\(P_++P_-=I\), every surviving energy pairing contains an incoming
factor or a tangential derivative. The incoming pointwise gain is
obtained by integrating the first-order equation along incoming free
rays. Third, the same cancellation controls the coefficient divergence
and the perturbation of the weighted null flux in the
variable-coefficient current. If an incoming factor is low order,
its pointwise decay supplies time integrability; if it is high order,
the weighted incoming flux provides the required spacetime control.
These estimates close an inequality of the form
\[
 X^2+Y^2\lesssim\varepsilon^2+k(X^2+XY),
\]
where \(X\) is the supremum of the commuted energy norm,
\(Y\) is the weighted incoming spacetime norm, and \(k\) is the
small bootstrap bound. In dimension two the additional spinor factor in
the cubic nonlinearity provides the necessary integrability in the
corresponding estimates.

For compact initial data, the support cone is established by an
exterior energy argument with a moving boundary, rather than by
assuming that every frozen characteristic speed is bounded by one.
The support property then shortens the relevant incoming ray
integration to bounded length on fixed cone strips. In dimension three,
integrating the projected transport equations yields the two
polarized profiles and the quantitative convergence described above.

These results suggest further study of weaker structural hypotheses, quadratic derivative
interactions in dimension two and global scattering beyond fixed retarded-time
strips, for which analysis of reduced interactions may be useful; see~\cite{PusateriShatah}.

\section{Local solutions and weighted initial energies}\label{sec:local}

We first prove the three-dimensional estimates, working initially with \(f\in C_c^\infty(\R^3;\C^4)\). If \(\|f\|_\infty\) is sufficiently
small, \(A^0(f)\ge\id/2\). A Hermitian matrix acts as a real symmetric matrix
on the eight real spinor components. This change of variables preserves
positivity.
Kato's local theory~\cite{Kato} gives a unique solution in
\(C([0,T];H^N)\cap C^1([0,T];H^{N-1})\). Smooth data retain their
higher regularity over this interval. The local existence time has a positive
lower bound when the \(H^N\) norm stays bounded, \(A^0\) has a fixed positive
lower bound, and the solution takes values in a fixed compact subset of the
coefficient domain. We use these bounds to continue the solution. On any bounded time interval with these bounds, the characteristic
speeds are bounded in all directions. Finite propagation then gives
bounded spatial support on that interval for compactly supported data.

\begin{lemma}\label{lem:init}
Let \(f\in C_c^\infty\) have sufficiently small \(\varepsilon\) in
\eqref{eq:data}. Its local solution satisfies
\begin{equation}\label{eq:init}
 \sum_{|I|\le N}\norm{U_I(0)}_2^2\lesssim\varepsilon^2 .
\end{equation}
\end{lemma}
\begin{proof}
Cover space by a ball about the origin and dyadic annuli with
bounded overlap. On an annulus \(|x|\asymp R\) with \(R=2^k\ge1\),
set \(\phi(s,y)=R^{3/2}\psi(Rs,Ry)\). In the next display
\(\partial_0=\partial_s\) and \(\partial_j=\partial_{y_j}\).
\[
 [\Gamma^\mu-R^{-3/2}B^\mu(\phi)]\partial_\mu\phi
       =R^{-1/2}F(\phi,\phi).
\]
Choose a fixed smooth cutoff \(\chi\) equal to one near the rescaled
annulus. Let \(\phi_0=\phi(0,\cdot)\) and
\(a_R=\|\chi\phi_0\|_{H^N_y}\). The product rule and the change of
variables give
\[
 a_R^2\lesssim\sum_{|a|\le N}
        \int_{|x|\asymp R}R^{2|a|}|\partial_x^a f(x)|^2\dx
\]
on slightly enlarged annuli. Use the same estimate without rescaling
on the ball about the origin. The enlarged annuli have bounded
overlap, so the sum of the squared cutoff norms over all patches
is bounded by \(C\varepsilon^2\).

Write the rescaled equation as
\(\partial_s\phi=M_R^j(\phi)\partial_{y_j}\phi+G_R(\phi)\).
On a fixed small ball, the inverse time matrix, \(M_R^j\), and \(G_R\)
have derivatives of each fixed order bounded uniformly in \(R\).
The source satisfies \(G_R(0)=0\).
For \(j+|a|\le N\), each term of the initial jet
\(\partial_s^j\partial_y^a\phi(0)\) is a smooth coefficient of \(\phi_0\)
times a product of spatial jets of total order at most \(j+|a|\).
For the induction step, differentiate in \(s\). The equation replaces the time
derivative of \(\partial_y^b\phi\) by
\(\partial_y^b(M_R^l(\phi)\partial_{y_l}\phi+G_R(\phi))\).
The product and chain rules then use at most \(|b|+1\) spatial
derivatives. Differentiating a smooth coefficient introduces
\(\partial_s\phi\). The same equation bounds the order of the new spatial
derivative by one. A term with no differentiated factor is a smooth function
of \(\phi_0\) vanishing at zero, since the zero field solves the equation.
This proves the bound on the total derivative order.

The cutoff data agree with \(\phi_0\) near the target annulus. Hence the
recursion gives the same initial time derivatives there. In each product
put a spatial jet of highest order in \(L^2_y\). Each other factor has order at most \(N-2\), since two orders
above \(N-2\) would sum to more than \(N\). Put these factors in
\(L^\infty_y\) by \(H^2\hookrightarrow L^\infty\). The terms with no
differentiated factor have
\(L^2_y\) norm at most \(C a_R\) by vanishing at zero. Since \(a_R\lesssim
\varepsilon\), we get \(\|\partial_s^j\phi(0)\|_{H^{N-j}}\lesssim a_R\)
on the fixed target annulus. The rescaled generators have uniformly
bounded polynomial coefficients there at \(s=0\). The same holds for
the coefficients produced when a derivative hits an earlier coefficient
in the word. Translations carry \(R^{-1}\), and the normalization
\(R^{3/2}\) preserves \(L^2\). On each patch the commuted \(L^2\) norms at time zero are at most
\(C a_R\), using the cutoff norm at scale one on the ball.
Square and sum these bounds to obtain \eqref{eq:init}.
\end{proof}

\section{Commutation and preservation of the null condition}\label{sec:commute}

Write a generator as \(Z=X+\Sigma\), with \(\Sigma\) a constant matrix and
\(X\) a real vector field. Direct use of the Clifford relations gives
\begin{equation}\label{eq:comm-d}
 [\D,Z]=C_Z\D,\qquad C_{\partial_\mu}=C_{\widehat\Omega_{jk}}=0,\qquad
 C_{\widehat L_j}=\alpha^j,\qquad C_S=\id .
\end{equation}
For a boost, the vector field gives
\(\partial_j+\alpha^j\partial_t\). The spin part adds
\(\sum_{k\ne j}\alpha^j\alpha^k\partial_k\).
Their sum is \(\alpha^j\D\). Define the real constant matrix \(H\) by
\([\partial_\nu,X]=H_\nu{}^\mu\partial_\mu\).
Set \(T_Z=\Sigma+C_Z\) and \(g(\xi)=\Gamma^\mu\xi_\mu\).
Comparing the derivative coefficients in \eqref{eq:comm-d} gives the
first identity below.
\begin{equation}\label{eq:intertwine}
 g(H\xi)=T_Zg(\xi)-g(\xi)\Sigma,\qquad
 g(e^{sH}\xi)=e^{sT_Z}g(\xi)e^{-s\Sigma}.
\end{equation}
For the second identity, \(M(s)=g(e^{sH}\xi)\) satisfies
\(M'=T_ZM-M\Sigma\) with \(M(0)=g(\xi)\).

\begin{lemma}\label{lem:commute}
Write \(b(\xi;u)v=\xi_\mu B^\mu(u)v\) and
\(\QQ_b(u,v)=B^\mu(u)\partial_\mu v\). Define
\begin{align}
 b_Z(\xi;u)v&=T_Zb(\xi;u)v-b(H\xi;u)v
                  -b(\xi;\Sigma u)v-b(\xi;u)\Sigma v,\label{eq:bZ}\\
 F_Z(u,v)&=T_ZF(u,v)-F(\Sigma u,v)-F(u,\Sigma v).\label{eq:FZ}
\end{align}
If \(b\) at \(\xi=(1,-\omega)\) and \(F\) satisfy
\eqref{eq:null}, then \(b_Z\) and \(F_Z\) satisfy the same conditions.
In addition,
\begin{equation}\label{eq:comm-prod}
 (Z+C_Z)\QQ_b(u,v)=\QQ_b(Zu,v)+\QQ_b(u,Zv)+\QQ_{b_Z}(u,v).
\end{equation}
For the algebraic source, the same formula holds with \(F\) in place of
\(\QQ_b\) and \(F_Z\) in place of \(\QQ_{b_Z}\).
\end{lemma}
\begin{proof}
For each nonzero real null covector \(\xi\), condition \eqref{eq:null}
states that \(b(\xi;u)v,\allowbreak F(u,v)\in\im g(\xi)\) for \(u,v\in\ker g(\xi)\).
At \(\xi=(1,-\omega)\) the symbol is \(2P_-(\omega)\).
Every nonzero real null covector is a nonzero real multiple of one
of this form. The eigenvalues of \(g(\xi)\) are
\(\xi_0\pm|\xi_{\mathrm{sp}}|\), each with multiplicity two,
where \(\xi_{\mathrm{sp}}=(\xi_1,\xi_2,\xi_3)\). Hence a nonzero
real covector is null if and only if \(g(\xi)\) has rank two.
Both exponentials multiplying \(g(\xi)\) in \eqref{eq:intertwine} are
invertible. Thus \(e^{sH}\xi\) stays null and
\[
 \ker g(e^{sH}\xi)=e^{s\Sigma}\ker g(\xi),\qquad
 \im g(e^{sH}\xi)=e^{sT_Z}\im g(\xi).
\]
For \(u,v\in\ker g(\xi)\), the transformed inputs lie in
\(\ker g(e^{sH}\xi)\). Thus
\[
 e^{-sT_Z}b(e^{sH}\xi;e^{s\Sigma}u)e^{s\Sigma}v
\]
lies in the fixed space \(\im g(\xi)\). Taking the negative of the
derivative at \(s=0\) gives the null condition for \(b_Z\).
For \(F_Z\), the expression
\[
 e^{-sT_Z}F(e^{s\Sigma}u,e^{s\Sigma}v)
\]
also belongs to \(\im g(\xi)\) for all \(s\). The negative of its derivative
at \(s=0\) is \(F_Z(u,v)\). The product rule and \([X,\partial_\nu]=-H_\nu{}^\mu\partial_\mu\)
give \eqref{eq:comm-prod} and the corresponding formula for the algebraic source.
\end{proof}

The argument with the kernel and range does not require Hermitian
symmetry. For the generators used here, the derivative coefficients
in (\ref{eq:bZ}) remain Hermitian.
Indeed, \(T_Z=-\Sigma^*+c_ZI\), where \(c_S=1\) and \(c_Z=0\) for
the other generators. For real \(\xi\), put \(M=\xi_\mu B^\mu(u)\).
Then \(T_ZM-M\Sigma=c_ZM-\Sigma^*M-M\Sigma\) is Hermitian.
The other two terms in (\ref{eq:bZ}) also have Hermitian coefficients
since \(H\xi\) is real and each \(B^\mu\) takes Hermitian values.
This argument applies at every commutation. The energy identity uses
the original matrices on the left of (\ref{eq:commuted}).

\begin{corollary}\label{cor:commute}
For every word \(I\) one has
\begin{equation}\label{eq:commuted}
 A^\mu(\psi)\partial_\mu U_I=R_I .
\end{equation}
The right side is a finite sum of the following two types of terms.
\begin{align}
 &\QQ_{\widetilde b}(U_J,U_K), && |J|+|K|\le |I|,\quad |K|\le |I|-1,\label{eq:der-sources}\\
 &\widetilde F(U_J,U_K), && |J|+|K|\le |I|.\label{eq:alg-sources}
\end{align}
Every displayed symbol satisfies \eqref{eq:null}. In particular
a differentiated factor on the right has total order
\(|K|+1\le |I|\); the only terms at order \(|I|+1\) are retained
in the common Hermitian principal part.
\end{corollary}
\begin{proof}
For the empty word the right side is \(F(\psi,\psi)\).
Write \(\D U_I=\QQ_b(\psi,U_I)+R_I\). Apply \(Z+C_Z\) and use
\eqref{eq:comm-prod}. The term \(\QQ_b(\psi,ZU_I)\) moves to the left
with its original coefficient. In each derivative term of \(R_I\),
the word before the final translation has length at most \(|I|-1\). Adding \(Z\) raises it to at most
\(|I|\), before the final translation. The terms from commuting
\(\QQ_b(\psi,U_I)\) that stay on the right also have at most \(|I|\) fields
before that translation. The sum of the input word lengths in each term is
at most \(|I|+1\). Lemma~\ref{lem:commute} gives the null condition for the
new symbols.
\end{proof}

\section{Pointwise decay from the commuted energy}\label{sec:pointwise}

Fix an interval \([0,\tau]\) of smooth existence and set
\begin{equation}\label{eq:XY}
 X^2=\sup_{0\le t\le\tau}\sum_{|I|\le N}\|U_I(t)\|_2^2,\qquad
 Y^2=\sum_{|I|\le N}\int_0^\tau\|wP_-U_I(t)\|_2^2\dt .
\end{equation}
In this section assume \(X\le k\) and \(\varepsilon\le k\le1\).
The pointwise estimates below involve only \(X\), not \(Y\);
they may therefore be used in estimating the flux without a
circular assumption on an improved pointwise bound.
Write \(L_\pm=\partial_t\pm\partial_r\), and let
\(\tang=(L_+,\nabla_{\mathrm{tan}})\), where
\(\nabla_{\mathrm{tan},j}=\partial_j-\omega_j\partial_r\).
Use the exterior region \(\mathcal E_t=\{r\ge(1+t)/2\}\) and its complement
\(\mathcal I_t\).

\begin{lemma}\label{lem:decay}
Under these assumptions,
\begin{align}
 |U_I| &\lesssim k p^{-1}Q^{-1/2} && (|I|\le N-2),\label{eq:KS-point}\\
 |\partial U_I| &\lesssim k p^{-1}Q^{-3/2} && (|I|\le N-3),\label{eq:der-point}\\
 |\tang U_I| &\lesssim k p^{-2}Q^{-1/2}
                         && (|I|\le N-3,\ x\in\mathcal E_t),\label{eq:tan-point}\\
 |P_-U_I| &\lesssim k p^{-3/2} && (|I|\le N-4).\label{eq:good-point}
\end{align}
\end{lemma}
\begin{proof}
We use the following spinor version of the three-dimensional
Klainerman--Sobolev inequality~\cite{Klainerman}.
\begin{equation}\label{eq:KS}
 pQ^{1/2}|v(t,x)|\lesssim\sum_{|J|\le2}\|Z^Jv(t)\|_2 .
\end{equation}
To get \eqref{eq:KS}, apply the scalar inequality to each
spinor component. An ordinary field is its spinorial version minus
a constant spin matrix. The identity \(Z(Mv)=MZv+[\Sigma,M]v\) for
constant \(M\) moves these matrices to the left. This keeps the
number of fields at most two. Taking \(v=U_I\) in
\eqref{eq:KS} gives \eqref{eq:KS-point}. With \(L_j,\Omega_{jk}\)
denoting the ordinary boosts and rotations, extend the rotations by
\(\Omega_{mj}=-\Omega_{jm}\) and \(\Omega_{jj}=0\). For \(r>0\), the identities
\[
 (t\pm r)L_\pm=S\pm\omega_j L_j,\qquad
 \nabla_{\mathrm{tan},j}=r^{-1}\omega_m\Omega_{mj}
\]
imply
\begin{equation}\label{eq:tan-geometry}
 |\tang v|\lesssim p^{-1}\sum_{|J|\le1}|Z^Jv|
      \quad\text{on }\mathcal E_t,\qquad
 |\partial v|\lesssim Q^{-1}\sum_{|J|\le1}|Z^Jv|.
\end{equation}
For the tangential bound on \(\mathcal E_t\), use \(p\le3r\) and
\(p\asymp t+r\).
For the full derivative bound, use translations when \(|q|\le1\)
or \(t+r\le4\), so that \(Q\) is bounded. In the remaining region
with \(r\ge t/2\), both \(r\) and \(t+r\) are comparable to \(p\)
and \(|q|\asymp Q\). The identities for \(L_\pm\) and \(\nabla_{\mathrm{tan}}\) then give the
bound with \(Q^{-1}\) for every first derivative. In \(r<t/2\) with \(t+r>4\), use
\((t^2-r^2)\partial_t=tS-x^jL_j\) and
\(t\partial_j=L_j-x_j\partial_t\), since \(Q\asymp t\) and
\(t^2-r^2\gtrsim t^2\). The interior formulas apply at \(r=0\) as well.
This yields \eqref{eq:der-point} and \eqref{eq:tan-point}.

In the interior \(Q\gtrsim p\), so \eqref{eq:KS-point} bounds the full
spinor by \(Ckp^{-3/2}\). In the exterior, write the free operator as the sum of
\(P_+L_+\), \(P_-L_-\), and \(\alpha^j\nabla_{\mathrm{tan},j}\).
The \(P_-\) projection of the first term is zero. The second
gives \(L_-(P_-U_I)\), since \(P_-(\omega)\) is constant along the ray.
\begin{equation}\label{eq:incoming}
 L_-(P_-U_I)=-P_-\alpha^j\nabla_{\mathrm{tan},j}U_I+P_-\D U_I .
\end{equation}
Let \(c=t+r\). Along the incoming ray \((s,(c-s)\omega)\), \(0\le s\le t\),
the radius increases as \(s\) decreases, while the exterior threshold
\((1+s)/2\) decreases. The ray stays in the exterior, with \(p=1+c\) and \(Q=1+|2s-c|\). From
\eqref{eq:KS} and Lemma~\ref{lem:init}, the initial value on the ray at \(s=0\) is
\(O(\varepsilon p^{-3/2})\). On the ray the angular term is bounded by \(Ck p^{-2}Q^{-1/2}\).
Corollary~\ref{cor:commute} gives
\(\D U_I=\QQ_b(\psi,U_I)+R_I\). If \(|I|\le N-4\), the pointwise bounds
\eqref{eq:KS-point}--\eqref{eq:der-point} apply to every factor in this
expression.
The derivative and algebraic sources are bounded by \(Ck^2p^{-2}Q^{-2}\)
and \(Ck^2p^{-2}Q^{-1}\), respectively, using the full spinor bounds.
To integrate on the ray, split at \(s=c/2\) if this point is in the
interval. The integrals of \(Q^{-1/2}\), \(Q^{-2}\), and \(Q^{-1}\)
are at most \(Cp^{1/2}\), \(C\), and \(C\log(2+p)\), respectively.
With the initial value these estimates give \eqref{eq:good-point}.
\end{proof}

The bound \eqref{eq:good-point} applies to \(P_-\partial_\mu U_J\)
when \(|J|+1\le N-4\), since a translation followed by the word \(J\)
is a word of length \(|J|+1\).

\section{The variable-coefficient current}\label{sec:current}

Define \(h(q)=\ang{q}^{-1-\delta}\) and
\(W(q)=\exp(-\int_0^q h(a)\,da)\).
Since \(h\) is integrable on \(\R\), \(W\) is bounded above
and below by positive constants. Also \(h\asymp w^2\).
Suppose \(V\) solves \(A^\mu(\psi)\partial_\mu V=R\). Hermitian symmetry
and \(\partial_\mu q=(1,-\omega)\) give
\begin{equation}\label{eq:current}
 \begin{split}
 \partial_\mu(W V^* A^\mu V)+2Wh|P_-V|^2
  ={}&2W\Ree(V^*R)-WV^* B^\mu(\partial_\mu\psi)V\\
    &+WhV^*H_\omega(\psi)V .
 \end{split}
\end{equation}
Here \(\partial_\mu B^\mu(\psi)=B^\mu(\partial_\mu\psi)\) uses real-linearity.
The sign of the weighted term on the left follows from
\(A^0-\omega_j A^j=2P_--H_\omega(\psi)\) and \(W'=-Wh\).
The weight is smooth for \(r>0\) and Lipschitz at \(r=0\).
Integrate over \(r>\rho\). The area of the inner sphere is
\(O(\rho^2)\), and the current is bounded there on bounded time
intervals for the smooth solution. The inner boundary flux therefore
vanishes as \(\rho\downarrow0\).
In the small state neighborhood, \(\id/2\le A^0(\psi)\le2\id\).
Since \(W\asymp1\), the weighted energy at each time is then comparable
to \(\|V(t)\|_2^2\).

\begin{lemma}\label{lem:coeff}
For \(V=U_I\), \(X\le k\) and \(\varepsilon\le k\le1\), the spacetime
integrals of the absolute values of the last two terms of
\eqref{eq:current}, summed over \(|I|\le N\), are bounded by
\(Ck(X^2+XY)\) on \([0,\tau]\).
\end{lemma}
\begin{proof}
For any spinor \(v\), write \(v_\pm=P_\pm v\).
Decompose \(V=V_++V_-\) and \(u=u_++u_-\).
The all-outgoing term vanishes by \eqref{eq:null}, so
\begin{equation}\label{eq:coefficient}
 |V^*H_\omega(u)V|\lesssim |u_-||V|^2+|u||V_-||V|.
\end{equation}
For the flux term, set \(u=\psi\) in \eqref{eq:coefficient}. In the
first term, use \(h\lesssim1\) and the time-integrable bound
\(\|\psi_-(t)\|_\infty\lesssim k(1+t)^{-3/2}\). In the second term, use
\(h\lesssim w\) and \(\|\psi(t)\|_\infty\lesssim k(1+t)^{-1}\).
Apply Cauchy--Schwarz in time with \(\|wV_-\|_2\).

In \(\mathcal I_t\), \eqref{eq:der-point} gives
\(|\partial\psi|\lesssim k(1+t)^{-5/2}\) because \(Q\gtrsim p\). In \(\mathcal E_t\) write
\[
 B^\mu(\partial_\mu\psi)=\tfrac12 H_\omega(L_-\psi)
       +\tfrac12(B^0+\omega_jB^j)(L_+\psi)
       +B^j(\nabla_{\mathrm{tan},j}\psi).
\]
The terms with \(L_+\) and \(\nabla_{\mathrm{tan}}\) have
\(L^\infty_x\) bound \(Ck(1+t)^{-2}\). For the term with \(L_-\), set
\(u=L_-\psi\) in \eqref{eq:coefficient}. The projected translations
in \(P_-L_-\psi\) are bounded by \(Ck(1+t)^{-3/2}\)
by Lemma~\ref{lem:decay}. For the term with \(V_-\), use the bound
\begin{equation}\label{eq:unweight-der}
 |w^{-1}\partial U_J|\lesssim k p^{-1}Q^{-1+\delta/2}
           \lesssim k(1+t)^{-1},\qquad |J|\le N-3.
\end{equation}
The factor \(w^{-1}\) is paired with \(w V_-\). In both the flux and
divergence estimates, Cauchy--Schwarz gives
\[
 \int_0^\tau k(1+t)^{-1}\|wV_-\|_2\|V\|_2\dt
     \lesssim kX\left(\int_0^\tau\|wV_-\|_2^2\dt\right)^{1/2}.
\]
An integrable coefficient gives a bound of
\(Ck\|V\|_{L^\infty_tL^2_x}^2\). The terms with \(wV_-\) use the
last display. Sum over the commuted fields to get \(Ck(X^2+XY)\).
\end{proof}

\section{Top-order source estimates}\label{sec:top}

Write \(\widetilde B^\mu\) for the coefficients of \(\widetilde b\) and set
\(\widetilde H_\omega=\widetilde B^0-\omega_j\widetilde B^j\). In the
exterior,
\[
 \QQ_{\widetilde b}(u,v)=
 \tfrac12\widetilde H_\omega(u)L_-v
 +\tfrac12(\widetilde B^0+\omega_j\widetilde B^j)(u)L_+v
 +\widetilde B^j(u)\nabla_{\mathrm{tan},j}v .
\]
The first term contains \(\widetilde H_\omega\), which satisfies
\eqref{eq:null}. The energy pairing therefore obeys
\begin{equation}\label{eq:trilinear}
 \begin{split}
 |V^*\QQ_{\widetilde b}(u,v)|\lesssim{}&
 |V_-||u||\partial v|+|V||u_-||\partial v|\\
 &+|V||u||P_-\partial v|+|V||u||\tang v|.
 \end{split}
\end{equation}
For the \(L_-\) term, split each of the three spinor factors into its two
projections. The term with three outgoing factors vanishes. In
\eqref{eq:trilinear}, \(P_-\) acts on the derivative of \(v\).
For \(V^*\widetilde F(u,v)\), the first three terms with \(\partial v\)
replaced by \(v\) suffice.

\begin{lemma}\label{lem:source}
For the sources in \eqref{eq:commuted}, if \(X\le k\) and
\(\varepsilon\le k\le1\), then
\begin{equation}\label{eq:source}
 \sum_{|I|\le N}\int_0^\tau\!\!\int |U_I^*R_I|\dx\dt
     \lesssim k(X^2+XY).
\end{equation}
\end{lemma}
\begin{proof}
A source term has \(V=U_I\), \(u=U_J\), \(v=U_K\) for indices with
\(|J|+|K|\le N\). Call an index low if its length is at most
\(m=\lfloor N/2\rfloor\). At least one input has a low index because \(|J|+|K|\le N\).
Since \(N\ge10\), \(m+1\le N-4\), so the incoming estimate also
applies after one translation of a low input. In the interior use the ordinary product estimate
with the low factor in \(L^\infty\). Its bound is \(Ck(1+t)^{-3/2}\)
or \(Ck(1+t)^{-5/2}\) if differentiated. The other input and \(V\)
are controlled in \(L^2_x\), since each differentiated input has
\(|K|\le N-1\) by \eqref{eq:der-sources}.

For the exterior, the bound
\begin{equation}\label{eq:unweight-u}
 |w^{-1}U_J|\lesssim k p^{-1}Q^{\delta/2}
      \lesssim k(1+t)^{-1+\delta/2}\qquad (|J|\le N-2)
\end{equation}
follows from \eqref{eq:KS-point} and \(Q\le p\). The bound is square-integrable in time because \(\delta<1\).
Use it on the low input when another factor carries the incoming
projection and the weight.

\smallskip\noindent
\emph{Low coefficient index \(|J|\le m\).}
In the first term of \eqref{eq:trilinear} pair \(wV_-\) with
\(w^{-1}u\), and put \(\partial v\) in \(L^\infty_tL^2_x\).
For the second term use \(\|u_-\|_\infty\lesssim k(1+t)^{-3/2}\).
In the third term pair \(wP_-\partial v\) with \(w^{-1}u\) and use
\(\|V\|_{L^\infty_tL^2_x}\). Since \(|K|+1\le N\), each component of \(wP_-\partial v\) has
\(L^2_{t,x}\) norm at most \(Y\).
For the last term,
\[
 \|\tang v\|_{L^2(\mathcal E_t)}
       \lesssim (1+t)^{-1}\sum_{|J'|\le1}\|Z^{J'}v\|_2
       \lesssim (1+t)^{-1} X .
\]
The product with the \(L^\infty_x\) bound for \(u\) has integrable time
factor \(k(1+t)^{-2}\). These four terms have bounds \(CkXY\),
\(CkX^2\), \(CkXY\), and \(CkX^2\), respectively.

\smallskip\noindent
\emph{Low differentiated index \(|K|\le m\).}
For the first two terms, put the weight on \(V_-\) and \(u_-\),
respectively, and use \eqref{eq:unweight-der} for \(\partial v\).
For the third, \(P_-\partial v\) has an \(L^\infty_x\) bound
\(Ck(1+t)^{-3/2}\) since \(|K|+1\le N-4\).
For the last term, \eqref{eq:tan-point} gives the integrable bound
\(Ck(1+t)^{-2}\) for the low derivative. In the first two terms, the
weighted factor uses \(Y\) and the unweighted factor uses \(X\).
In the third and fourth terms, both remaining factors use \(X\).

For an algebraic source, at least one factor is incoming by
\eqref{eq:null}. If an incoming input has a low index, use its
time-integrable \(L^\infty_x\) bound from \eqref{eq:good-point}.
The two other factors go in \(L^\infty_tL^2_x\), giving \(CkX^2\).
If the chosen incoming factor is a high input or the test spinor,
use its \(w\)-weighted norm from \(Y\). Apply \eqref{eq:unweight-u}
to a low input and bound the third factor by \(X\). This gives
\(CkXY\). Either algebraic input may have word length \(N\).
The table lists the exterior bounds for the four derivative terms and the
factor used for the weight or for time decay. Any remaining factor placed in
\(L^2_x\) is bounded by \(X\).
\[
\begin{array}{c|c|c}
 \text{Term in \eqref{eq:trilinear}} & |J|\le m\text{, low }u &
                      |K|\le m\text{, low }v\\ \hline
 |V_-||u||\partial v| & wV_-:\ kXY & wV_-:\ kXY\\
 |V||u_-||\partial v| & u_-\text{ in }L^\infty_x:\ kX^2 &
                         wu_-:\ kXY\\
 |V||u||P_-\partial v| & wP_-\partial v:\ kXY &
                         P_-\partial v\text{ in }L^\infty_x:\ kX^2\\
 |V||u||\tang v| & \tang v\text{ in }L^2_x:\ kX^2 &
                         \tang v\text{ in }L^\infty_x:\ kX^2
\end{array}
\]
Summing the finitely many bounds gives \eqref{eq:source}.
\end{proof}

\section{Uniform bounds and continuation}\label{sec:close}

The estimates have the following dependencies. Lemma~\ref{lem:init}
controls every initial commuted field by the spatially weighted data.
Corollary~\ref{cor:commute} retains the full principal operator and
bounds the maximum derivative order of the source terms.
Lemma~\ref{lem:decay} uses that commuted equation and the bootstrap
bound for \(X\), independently of \(Y\). Lemmas~\ref{lem:coeff} and
\ref{lem:source} then control all the terms in the weighted current,
using \(Y\) only for the weighted high-order incoming factors. This
order of estimates is what permits simultaneous closure at order \(N\).

We prove Theorem~\ref{thm:main} first for compactly supported smooth data.
The datum with \(\varepsilon=0\) gives the zero solution. For
\(\varepsilon>0\), choose \(M\) larger than the constant in the initial bound
\(X\le C\varepsilon\) from Lemma~\ref{lem:init}. At time zero \(Y=0\).
Continuity gives \(X,Y\le M\varepsilon\) on a short interval. On any
interval \([0,\tau]\) where these bounds hold, set \(k=M\varepsilon\).
For small \(k\), \eqref{eq:KS-point} places \(\psi\) in a fixed neighborhood
where \(\id/2\le A^0(\psi)\le2\id\).
Integrate \eqref{eq:current} for each \(U_I\) over \([0,t]\times\R^3\).
Use Lemma~\ref{lem:init}, then Lemmas~\ref{lem:coeff} and \ref{lem:source}
to bound all error terms on \([0,\tau]\). Take the supremum of the energy
bound over time and use the flux bound at \(t=\tau\) to get
\begin{equation}\label{eq:close}
 X^2+Y^2\le C_0\varepsilon^2+C_1 k(X^2+XY)
       \le C_0\varepsilon^2+C_2 k(X^2+Y^2).
\end{equation}
All constants are independent of \(\tau\) and the radius of initial support.
Take \(M\) large enough that \(M^2>8C_0\). Choose \(\varepsilon_0\) so that
\(C_2M\varepsilon_0\le1/2\), \(M\varepsilon_0\le1\), and the time matrix
bound holds on the interval above. Absorbing the last term in
\eqref{eq:close} gives \(X^2+Y^2\le2C_0\varepsilon^2<
M^2\varepsilon^2/4\).

The strict improvement and continuity extend the bound to every compact
time interval in the maximal interval of existence.
Spatial translations are in \(\Z\), so \(X\) controls
the spatial \(H^N\) norm required for continuation. The time matrix stays uniformly positive and the solution takes values
in a fixed small closed ball in the coefficient domain. Restarting the
local problem at any time gives a lifespan bounded below by the same
positive number. This rules out a finite maximal existence time. Lemma~\ref{lem:decay} gives the pointwise estimates with
the improved bound.

For Schwartz \(f\), take \(f_R=\chi(x/R)f\) with \(\chi\) smooth,
compactly supported, and equal to one near zero. In the weighted product rule,
each positive-order cutoff derivative of order \(|b|\) is supported where
\(\ang{x}\asymp R\), and
\(\ang{x}^{|a|}R^{-|b|}\lesssim\ang{x}^{|a-b|}\).
The weighted \(L^2\) tails tend to zero, so \(f_R\to f\) in the
weighted norm in \eqref{eq:data} and in every \(H^m\).
Write \(\varepsilon_R\) for the weighted norm of \(f_R\).
Then \(\varepsilon_R\to\varepsilon\). Choose the threshold for
Schwartz data smaller than the compact-data threshold. The compact-data
estimates then apply for all sufficiently large \(R\).

Fix \(T<\infty\), set \(v=\psi_R-\psi_{R'}\), and subtract the equations:
\begin{align*}
 A^\mu(\psi_R)\partial_\mu v
 &= F(v,\psi_R)+F(\psi_{R'},v)\\
 &\quad+
   [B^\mu(\psi_R)-B^\mu(\psi_{R'})]\partial_\mu\psi_{R'} .
\end{align*}
The uniform \(H^N\) estimates, the equation for \(\partial_t\psi_R\),
and positivity of the time matrix give uniform \(W^{1,\infty}\) bounds on
the coefficients. The same bounds give \(\partial\psi_{R'}\) uniformly in \(H^{N-1}\).
The Sobolev product estimate therefore bounds the
\(H^{N-1}\) norm of the right-hand side by \(C_T\|v\|_{H^{N-1}}\). Solving for \(\partial_t v\)
gives \(\|\partial v\|_{H^{N-2}}\le C_T\|v\|_{H^{N-1}}\).
After applying \(\partial_x^a\), \(|a|\le N-1\), each principal
commutator term is a constant times
\((\partial_x^b A^\mu(\psi_R))\partial_x^{a-b}\partial_\mu v\)
with \(b\le a\) componentwise and \(|b|\ge1\). After putting one
spatial derivative on \(A^\mu\), the remaining spatial derivatives
have total order at most \(N-2\). The \(H^N\) bound for \(\psi_R\)
bounds \(\partial_x A^\mu(\psi_R)\) in \(H^{N-2}\), and
\(\partial_\mu v\) has the bound just proved in that space.
The Sobolev product estimate at order \(N-2\) therefore bounds each term
in \(L^2_x\) by \(C_T\|v\|_{H^{N-1}}\).
The symmetric energy inequality and Gronwall's inequality give
\[
 \sup_{0\le t\le T}\|v(t)\|_{H^{N-1}}
       \le C_T\|f_R-f_{R'}\|_{H^{N-1}},
\]
with \(C_T\) independent of the cutoffs.
For each integer \(m>N\), first solve the equation for
\(\partial_t\psi_R\). The Moser estimates for the inverse time
matrix and the source give
\(\|\partial_t\psi_R\|_{H^{m-1}}\le C_{m,T}\|\psi_R\|_{H^m}\).
Here the lower time-matrix bound and the uniform \(H^N\) bound
control the constants. Apply up to \(m\) spatial derivatives to the
original symmetric system. In each principal commutator, the Moser
estimate puts either a first spatial derivative of \(A^\mu(\psi_R)\)
or \(\partial_\mu\psi_R\) in \(L^\infty_x\). The factor in the
higher Sobolev norm is bounded by \(C_{m,T}\|\psi_R\|_{H^m}\),
using the time-derivative bound when \(\mu=0\). These estimates
bound the derivative of the order-\(m\) energy by a constant times
that energy. Gronwall's inequality gives
\[
  \sup_{0\le t\le T}\|\psi_R(t)\|_{H^m}
       \le C_{m,T}\|f_R\|_{H^m}.
\]
For fixed \(m,T\), the constant \(C_{m,T}\) is independent of \(R\).
Since \(f_R\to f\) in \(H^m\), the higher norms are uniformly bounded
on \([0,T]\). For each integer \(m\ge N\), interpolate the Cauchy estimate in
\(H^{N-1}\) with the uniform bound in \(H^{m+1}\). This gives
convergence in \(C([0,T];H^m)\). Repeated use of the equation, solved for
\(\partial_t\psi_R\), gives convergence of the time derivatives. The limit is smooth on each finite interval and is
unique by local theory. Each \(U_I\) is a differential expression with
polynomial coefficients in \(t,x\). The convergence of the derivatives
therefore gives convergence of \(U_I\) on compact spacetime sets. Fatou's lemma on each time slice gives \eqref{eq:energy} with its
uniform constant. On every finite time interval it gives the
weighted spacetime bound. Then let the length of this interval tend
to infinity to obtain \eqref{eq:flux}. Local convergence gives the
pointwise bounds. This proves Theorem~\ref{thm:main}.

\section{Compact data and asymptotics along null rays}\label{sec:compact}

\subsection{The support cone and the incoming component}

Assume \(f\) is supported in \(\{r\le R\}\) with \(R>0\). Write
\(a(t)=t+R\) and define
\[
 E_{\mathrm{out}}(t)=\int_{r>a(t)}\psi^* A^0(\psi)\psi\dx .
\]
Use the unweighted current on the moving region \(r>a(t)\).
The outward normal on its inner boundary points toward the origin.
The motion of the boundary subtracts the energy density because
\(a'(t)=1\). This gives
\begin{align*}
 E_{\mathrm{out}}'(t)
 ={}&-\int_{r=a(t)}\psi^*(A^0-\omega_j A^j)\psi\,dS\\
 &+\int_{r>a(t)}
       \bigl(2\Ree(\psi^*F(\psi,\psi))
                    -\psi^*B^\mu(\partial_\mu\psi)\psi\bigr)\dx .
\end{align*}
The volume terms are bounded by \(C(t)E_{\mathrm{out}}\), where \(C(t)\)
depends on bounded pointwise norms of \(\psi\) and \(\partial\psi\).
The boundary integrand has the free term \(-2|P_-\psi|^2\) and a
correction bounded by \(C|\psi|^3\). For the correction use
\begin{equation}\label{eq:trace}
 \int_{r=a}|\psi|^3\,dS
 \le 3\int_{r>a}|\psi|^2|\partial_r\psi|\dx .
\end{equation}
For each \(\omega\), integrate the radial derivative of
\(r^2|\psi(t,r\omega)|^3\) from \(a\) to infinity.
The term \(2r|\psi|^3\) is nonnegative. The term where the derivative
hits \(\psi\) is bounded in absolute value by
\(3r^2|\psi|^2|\partial_r\psi|\). Finite propagation makes the term
at infinity zero on bounded time intervals. Integrating in \(\omega\)
gives \eqref{eq:trace}. Its right side is bounded by
\(C\|\partial_r\psi(t)\|_\infty E_{\mathrm{out}}(t)\).
Hence
\(E_{\mathrm{out}}'(t)\le C(t) E_{\mathrm{out}}(t)\).
Because the initial exterior energy vanishes, Gronwall's inequality
proves \(\operatorname{supp}\psi(t)\subset\{r\le t+R\}\). This cone also
contains the support for the model \eqref{eq:model} in \ref{sec:explicit-models},
whose speed at some nonzero frozen states is greater than \(1\). There is no conflict: the argument uses
vanishing of the field in the exterior, not an upper bound on the
characteristic speeds at arbitrary nonzero states.

At a point with \(|q|\le L\) and sufficiently large \(t\), apply
\eqref{eq:incoming} on the incoming ray with \(c=t+r\). The initial value is
zero because \(c>R\). A point of the ray can contribute to the integral only when
\(c-s\le s+R\), or \(s\ge(c-R)/2\). Since the last time on the ray is
\(t\), the contributing part has length at most \((q+R)/2\) for
\(q\ge-R\). For \(q<-R\), it is empty. On that part
the angular term and both source terms in Lemma~\ref{lem:decay} are
\(O(\varepsilon(1+c)^{-2})\). This proves \eqref{eq:compact} for large
time. The constants for bounded time follow from Theorem~\ref{thm:main}.
Theorem~\ref{thm:compact} follows.

\subsection{The leading profiles}

We prove Corollary~\ref{cor:profiles} by integrating the
projected transport equations to find the outgoing and incoming profiles.

\begin{proof}[Proof of Corollary~\ref{cor:profiles}]
Write \(\alpha_\omega=\alpha\cdot\omega\) and
\(T_j=\alpha^j-\omega_j\alpha_\omega\). Then
\(\nabla_{\mathrm{tan},j}P_+=T_j/(2r)\) and
\(P_+\alpha^jP_+=\omega_jP_+\). Since
\(\sum_j\alpha^j T_j=2I\) and
\(\omega_j\nabla_{\mathrm{tan},j}=0\), the product rule gives
\[
 P_+\alpha^j\nabla_{\mathrm{tan},j}(P_+U)
   =(2r)^{-1}P_+\textstyle\sum_j\alpha^jT_j U
   = r^{-1}P_+U .
\]
The last identity supplies the \(P_+U\) term when \(L_+\) acts on
\(rP_+U\). Projecting the free operator gives
\begin{equation}\label{eq:outgoing}
 L_+(rP_+U)=rP_+\D U-rP_+\alpha^j\nabla_{\mathrm{tan},j}(P_-U).
\end{equation}
The modified rotations commute with multiplication by \(P_\pm\),
since \(\Omega_{jk}(\alpha\cdot\omega)+
[\alpha^j\alpha^k/2,\alpha\cdot\omega]=0\).
To estimate a tangential derivative of \(P_-U_I\), write it as
\(r^{-1}\omega_m\Omega_{mj}(P_-U_I)\). Replace the ordinary rotation
by the modified one minus its constant spin matrix. Then
\eqref{eq:compact} applies both to the original word and to the word
with one more field, giving for \(|I|\le N-5\)
\[
 |\nabla_{\mathrm{tan}}(P_-U_I)|\lesssim_{R,L}\varepsilon r^{-3}
       \qquad (|q|\le L,\ r\ \text{large}).
\]
In \(P_+\D U_I\), the part of a term with \(L_-\) in which both
inputs are outgoing is zero. The same is true for the algebraic source. Each product that remains contains an
incoming factor or a tangential derivative. On the strip that factor is
\(O_{R,L}(\varepsilon r^{-2})\) by \eqref{eq:compact} or
\eqref{eq:tan-point}. For an incoming derivative, apply \eqref{eq:compact}
after adding one translation, which is allowed since \(|I|\le N-5\).
The other factor is \(O_{R,L}(\varepsilon r^{-1})\) by
\eqref{eq:KS-point} and \eqref{eq:der-point}. Thus
\(|P_+\D U_I|\lesssim_{R,L}\varepsilon^2 r^{-3}\).
Choose the starting radius \(r_0>1+L\) large enough that \(r\sim t\) on the
whole strip for \(r\ge r_0\). Along fixed
\(q,\omega\), \(d/dr=L_+\), and \eqref{eq:outgoing} gives
\[
 \left| \frac{d}{dr}\big(rP_+U_I(r+q,r\omega)\big) \right|
     \lesssim_{R,L}\varepsilon r^{-2}.
\]
Integrating on \([r,\infty)\) gives uniform limits for \(rP_+U_I\) with errors
\(O_{R,L}(\varepsilon r^{-1})\).
To get convergence of the \(q\) derivative of \(rP_+\psi\), apply the same
estimate to \(U=\partial_t\psi\). For the angular derivatives, use
\[
 \Omega_{jk}(rP_+\psi)=rP_+\widehat\Omega_{jk}\psi
                           -\tfrac12\alpha^j\alpha^k rP_+\psi .
\]
The rotations span the tangent space at every point of the sphere. In local charts, the functions and their first derivatives converge
uniformly at rate \(O_{R,L}(\varepsilon r^{-1})\). The limits of the
derivatives are the first derivatives of \(a\), which gives
\eqref{eq:out-profile} on the whole strip, including \(q=-R\) when it
lies in the strip. The limits vanish for
\(q<-R\) by the support cone.

For the incoming profile, use \eqref{eq:incoming} for the empty word, so that
\(U=\psi\). On the part of the incoming ray where the integrand can be
nonzero, set
\(\sigma=2s-(t+r)\), so \(ds=d\sigma/2\) and the ray radius is
\(r_s=r+(q-\sigma)/2\). The point \(s=t\) has \(\sigma=q\). The support condition
restricts the contributing times to \(s\ge(t+r-R)/2\), where
\(\sigma\ge-R\). Thus the interval is \([-R,q]\) for \(q\ge-R\)
and sufficiently large \(r\) on a fixed strip.
On this interval, \(|\sigma|\le\max(R,L)\) and
\(r_s=r+O_{R,L}(1)\). Apply
\eqref{eq:out-profile}, \eqref{eq:compact}, and \eqref{eq:tan-point}
on the strip of width \(\max(R,L)\). At the point \((s,r_s\omega)\)
on the ray, with \(a\) evaluated at \((\sigma,\omega)\), these estimates give
\[
 r_s\psi=a+O_{R,L}(\varepsilon r_s^{-1}),\qquad
 r_s\partial_\mu\psi=(1,-\omega)_\mu\partial_\sigma a+
                       O_{R,L}(\varepsilon r_s^{-1}).
\]
Since \(\partial_q\) at fixed radius is \(\partial_t\), the \(C^1\) bound
in \eqref{eq:out-profile} gives the outgoing part of the time derivative.
Use \eqref{eq:compact} for its incoming part. The spatial derivatives follow
from \(\partial_j=\omega_j(L_+-\partial_t)+\nabla_{\mathrm{tan},j}\) and the
bounds for \(L_+\psi\) and \(\nabla_{\mathrm{tan}}\psi\).
The corresponding angular expansion is
\(r_s^2\nabla_{\mathrm{tan},j}\psi=
 \nabla^{\mathbb S^2}_j a+O_{R,L}(\varepsilon r_s^{-1})\),
using the \(C^1\) convergence and the bound on angular derivatives of
\(P_-\psi\) above. Insert these expansions in \eqref{eq:incoming} and use
\(r^2/r_s^2=1+O_{R,L}(r^{-1})\).
After multiplication by \(r^2\), the angular error is
\(O_{R,L}(\varepsilon/r)\). The two quadratic product errors are
\(O_{R,L}(\varepsilon^2/r)\). The leading integrand has size
\(O_{R,L}(\varepsilon)\) by the profile bounds. Replacing
\(r^2/r_s^2\) by \(1\) therefore adds an error of size
\(O_{R,L}(\varepsilon/r)\).
Integration over \([-R,q]\) with \(ds=d\sigma/2\) gives
\eqref{eq:in-profile} and \eqref{eq:in-integral}. For \(q<-R\) the field
and the profile both vanish.
\end{proof}

The proof of sharpness (Corollary~\ref{cor:sharp}) is deferred to
\ref{sec:profile-sharpness}, where it is given for the explicit
quasilinear model \eqref{eq:model}.

\section{Smooth principal coefficients and their quadratic jet}
\label{sec:smooth}

In three space dimensions the null condition concerns the terms of degree
two, counting a derivative of the spinor as one factor. For the principal matrices, this condition tests their linear term in
the spinor, because that term multiplies one derivative. The matrices
may have smooth higher-order terms.

\begin{theorem}\label{thm:smooth}
In three space dimensions consider
\begin{equation}\label{eq:smooth-system}
 [\Gamma^\mu-B^\mu(\psi)-G^\mu(\psi)]\partial_\mu\psi
              =F(\psi,\psi)+f_{\ge3}(\psi),
\end{equation}
where \(B^\mu\) and \(F\) are as in Theorem~\ref{thm:main}.
Near zero, assume that \(G^\mu\) is smooth and Hermitian with
\(G^\mu(z)=O(|z|^2)\), and that \(f_{\ge3}\) is smooth with
\(f_{\ge3}(z)=O(|z|^3)\).
For Schwartz data with sufficiently small \(\varepsilon\) in
\eqref{eq:data}, the conclusions of Theorems~\ref{thm:main}
and \ref{thm:compact} hold. The constants and the smallness threshold
may also depend on \(G^\mu\) and \(f_{\ge3}\). For compact data,
\eqref{eq:out-profile}--\eqref{eq:in-integral} hold with the same formula
for \(d\) in terms of \(a\), \(B\), and \(F\).
\end{theorem}

\begin{proof}
The full time matrix is positive for small \(\|\psi\|_\infty\).
For \eqref{eq:init}, use the rescaling in Section~\ref{sec:local}.
In the equation for \(\phi\), the added principal term uses
\(G^\mu(R^{-3/2}\phi)\) and the added source is
\(R^{5/2}f_{\ge3}(R^{-3/2}\phi)\).
Taylor's formula bounds their derivatives on a fixed small ball
uniformly for \(R\ge1\). The time-jet recursion in Lemma~\ref{lem:init} therefore gives
\eqref{eq:init}.

Differentiate the coefficient maps in the real spinor coordinates.
For \(Z=X+\Sigma\), the product rule and \eqref{eq:comm-d} give
\begin{align}
 (Z+C_Z)\bigl(G^\mu(\psi)\partial_\mu V\bigr)
 &=G^\mu(\psi)\partial_\mu(ZV)
   +\bigl(dG^\mu(\psi)[Z\psi]+E_Z^\mu(\psi)\bigr)\partial_\mu V,
 \label{eq:smooth-product}\\
 E_Z^\mu(z)
 &=T_ZG^\mu(z)-G^\mu(z)\Sigma-H_\nu{}^\mu G^\nu(z)
                   -dG^\mu(z)[\Sigma z].\notag
\end{align}
If the coefficients \(G^\mu\) vanish to order \(d\) at zero, then
so do the corrections \(E_Z^\mu\). In the derivative term of
\(E_Z^\mu\), the loss of one order in \(dG^\mu(z)\) is made up
by the factor \(\Sigma z\). For a vector-valued source \(f\) the
corresponding identity is
\[
 (Z+C_Z)f(\psi)
    =df(\psi)[Z\psi]+T_Zf(\psi)-df(\psi)[\Sigma\psi].
\]

When we repeat \eqref{eq:smooth-product}, the operator \(X\) can act on a
spinor factor or on a coefficient. Acting on a coefficient of \(\psi\)
gives a derivative of that coefficient applied to
\(X\psi=Z\psi-\Sigma\psi\). Replacing \(XU_J\) by \(ZU_J-\Sigma U_J\) adds at
most one to the word length. The commutator of \(X\) with a final translation
is a constant linear combination of translations, so it adds nothing to the
word length. A differentiated coefficient is a sum of terms obtained by
applying \(D^\ell G\) to \(U_{J_1},\ldots,U_{J_\ell}\), with possible constant
matrices on the arguments or the result. The sum of the word lengths,
including the word on the differentiated spinor, is at most \(|I|\). If \(\ell<d\), expand the \(\ell\)-th Fr\'echet derivative about
zero; the vanishing of \(G\) and its derivatives through order \(d-1\)
gives the integral Taylor formula to write the coefficient with \(d-\ell\)
additional factors of \(\psi\). The formula is
\[
 D^\ell G(z)=
 \frac{1}{(d-\ell-1)!}
 \int_0^1(1-s)^{d-\ell-1}D^dG(sz)[z^{d-\ell},\cdot]\,ds .
\]
Here \([z^{d-\ell},\cdot]\) denotes \(d-\ell\) repeated arguments equal
to \(z\), with the other \(\ell\) arguments left open. Terms with
\(\ell\ge d\) already contain at least \(d\) spinors.

Use the first term in \eqref{eq:smooth-product} to keep the term with the full
word on the differentiated spinor on the Hermitian left-hand side. All other
derivative terms have \(\partial U_K\) with \(|K|+1\le |I|\). Indeed, at least one field in the word acted on a coefficient or
produced a correction without adding a field to \(U_K\). With \(d=2\) for the
principal coefficient and \(d=3\) for the source, each remainder has
at least three spinor factors, including the differentiated factor
when present. The total length of the words before that final
translation is at most \(|I|\).

In the energy pairing, put a factor with the longest word in
\(L^\infty_tL^2_x\). Since the sum of word lengths is at most \(N\),
every other factor has word length at most \(\lfloor N/2\rfloor\). The pointwise estimates of Lemma~\ref{lem:decay}
also apply to a low factor with a final derivative. At least two factors are
bounded in \(L^\infty_x\). Their product is bounded by \(Ck^2(1+t)^{-2}\).
Extra factors are bounded by constants since \(k\le1\).
The factor put in \(L^\infty_tL^2_x\) has order at most \(N\), including any
final derivative.
Pairing with \(U_I\) in \(L^2_x\) and integrating yields \(Ck^2X^2\).
The added current terms pair \(U_I\) with the matrices
\(\partial_\mu G^\mu(\psi)\) and \(h(G^0-\omega_jG^j)(\psi)\).
The bound below and boundedness of \(h\) give a time-integrable
coefficient. The two spinor factors go in \(L^2_x\), so the sum
of the integrated pairings is bounded by \(Ck^2X^2\).
\begin{multline*}
 \sum_{\mu=0}^3\|G^\mu(\psi)(t)\|_\infty
         +\left\|\sum_{\mu=0}^3 \partial_\mu G^\mu(\psi)(t)\right\|_\infty\\
 \lesssim \|\psi(t)\|_\infty^2
          +\|\psi(t)\|_\infty\|\partial\psi(t)\|_\infty
 \lesssim k^2(1+t)^{-2}.
\end{multline*}
The bounds for \(\psi\) and \(\partial\psi\) used here follow from
\eqref{eq:KS-point} and \eqref{eq:der-point}, purely geometric
consequences of \(X\le k\). The incoming estimate for the smooth
problem follows next, before it is used in the quadratic current
terms. In \eqref{eq:incoming}, for \(|I|\le N-4\) all added spinor
factors obey the ordinary pointwise bounds. There are at least
three factors, including in \(G^\mu(\psi)\partial_\mu U_I\).
Their product on the ray is bounded by \(Ck^3p^{-3}Q^{-3/2}\).
The integral of \(Q^{-3/2}\) along the ray is bounded, so the added
terms contribute \(O(k^3p^{-3})\). Thus Lemma~\ref{lem:decay} still
holds. The estimates of Sections~\ref{sec:current} and \ref{sec:top} still
apply to the terms from the quadratic jet. When passing to the cutoff limit,
use the tame composition and difference estimates in \(H^{N-1}\) from
Section~\ref{sec:close} on the same small state ball. They apply to the smooth
principal matrices, the inverse of the time matrix, and the smooth source. For the smooth equation, the right side of \eqref{eq:close} has an
additional term \(Ck^2X^2\). For small \(k\), the sum of the error terms
is at most \((X^2+Y^2)/2\). The continuation argument then gives the
global bounds.

For compactly supported data, apply the support proof to the full current.
The added boundary term is \(O(|\psi|^4)\), which is bounded by
\(C|\psi|^3\) for small \(\psi\). On a fixed \(q\)-strip the added
terms in the incoming equation are \(O(\varepsilon^3 r^{-3})\) for
\(|I|\le N-4\), by the ordinary pointwise bounds. The same bounded
incoming-ray interval used in Section~\ref{sec:compact} then gives
\eqref{eq:compact}. For the profiles, the added terms in both projections
are \(O(\varepsilon^3 r^{-3})\), also for the commuted fields used to prove
\(C^1\) convergence. Multiplication by \(r\) gives an integrable error
for the outgoing profile. Multiplication by \(r^2\) gives
\(O(\varepsilon^3 r^{-1})\) on a bounded integration interval, so the added
terms make no contribution to \eqref{eq:in-integral}.
\end{proof}

\begin{corollary}\label{cor:symmetrizable}
Consider the three-dimensional system
\(\widetilde A^\mu(\psi)\partial_\mu\psi=\widetilde{\mathcal F}(\psi)\),
with smooth coefficients and source near zero and expansions
\[
 \widetilde A^\mu(z)=\Gamma^\mu-\widetilde B^\mu(z)+O(|z|^2),
 \qquad
 \widetilde{\mathcal F}(z)=F(z,z)+O(|z|^3).
\]
Here \(\widetilde B^\mu\) is real-linear and \(F\) is real-bilinear.
Impose the two equalities in \eqref{eq:null}, using
\(\widetilde H_\omega(u)=\widetilde B^0(u)-\omega_j\widetilde B^j(u)\)
for the linear principal term. Suppose a smooth positive Hermitian
matrix \(S(z)\) with \(S(0)=I\) makes \(S(z)\widetilde A^\mu(z)\)
Hermitian near zero for every \(\mu\). For Schwartz data with sufficiently small \(\varepsilon\) in
\eqref{eq:data}, the existence, uniqueness, energy, decay, support, and
profile conclusions of Theorem~\ref{thm:smooth} hold. The smallness
threshold may depend on \(\widetilde A^\mu\), \(\widetilde{\mathcal F}\),
and \(S\). The positive time matrix in the energy is
\(S(\psi)\widetilde A^0(\psi)\ge I/2\).
The incoming profile formula uses \(F\) and may use either the
original or the symmetrized linear principal jet.
\end{corollary}
\begin{proof}
Multiplying by \(S(\psi)\) gives the principal matrices
\(A^\mu(z)=S(z)\widetilde A^\mu(z)\) and a source
\(S(z)\widetilde{\mathcal F}(z)=F(z,z)+O(|z|^3)\), with smooth
remainders. The Hermitian linear perturbation is
\[
 B^\mu(z)=\widetilde B^\mu(z)-S_1(z)\Gamma^\mu,\qquad
 S_1(z)=dS(0)[z]
\]
with the real Fr\'echet derivative. At the null covector \((1,-\omega)\)
the correction is \(-2 S_1(u)P_-\), which annihilates every outgoing
\(v\). Hence \eqref{eq:null} holds and Theorem~\ref{thm:smooth}
applies with the positive matrix \(A^0\). In \eqref{eq:in-integral}, \(\partial_\sigma a\) is outgoing because
\(a=P_+(\omega)a\) and \(P_+(\omega)\) is independent of \(\sigma\).
Hence \(-2S_1(a)P_-\partial_\sigma a=0\), so either linear
principal term gives the same profile formula.
\end{proof}

\ref{sec:explicit-models} includes an example in which the
original time matrix is not Hermitian but a smooth local symmetrizer
makes it positive Hermitian.

\section{Proof of the two-dimensional theorem}
\label{sec:two}

Throughout this section we work in two space dimensions with
\(\psi\in\C^2\), \(\alpha^1=\sigma_1\), \(\alpha^2=\sigma_2\),
and the cubic system \eqref{eq:twopde} of
Section~\ref{sec:main}, under the projected condition \eqref{eq:twonull}.
In particular \(\Z\) contains two boosts and one spatial rotation.

\begin{proof}[Proof of Theorem~\ref{thm:two}]
We use the three-dimensional argument with the following changes for two
space dimensions and cubic terms.

\smallskip\noindent
\emph{Local data and commutation.}
The Hermitian \(2\times2\) time matrix is uniformly positive
for small \(\psi\) and gives a real symmetric positive time matrix
on the four real spinor components.
Rescaling an annulus by \(\phi(s,y)=R\psi(Rs,Ry)\)
gives factors \(R^{-2}\) for \(B_2^\mu\) and \(R^{-1}\) for \(F_3\).
The time-jet recursion of Lemma~\ref{lem:init} applies with
\(H^2(\R^2)\hookrightarrow L^\infty\) and gives \eqref{eq:init}.
The commutator \eqref{eq:comm-d} and the symbol identity
\eqref{eq:intertwine} hold with the two-dimensional matrices. For the coefficient symbol
\(b_2(\xi;u_1,u_2)v=\xi_\mu B_2^\mu(u_1,u_2)v\), define
\begin{align*}
 b_{2,Z}(\xi;u_1,u_2)v={}&T_Z b_2(\xi;u_1,u_2)v-b_2(H\xi;u_1,u_2)v
       -b_2(\xi;\Sigma u_1,u_2)v\\
 &{}-b_2(\xi;u_1,\Sigma u_2)v-b_2(\xi;u_1,u_2)\Sigma v.
\end{align*}
This is \(-\partial_s|_{s=0}\) of
\(e^{-sT_Z}b_2(e^{sH}\xi;e^{s\Sigma}u_1,e^{s\Sigma}u_2)e^{s\Sigma}v\).
For a nonzero real null covector \(\xi\), write
\(\xi=\xi_0(1,-\omega)\), where
\(\omega\in\mathbb S^1\). Then \(g(\xi)=2\xi_0P_-(\omega)\).
In the Pauli representation
\[
 g(\xi)=\begin{pmatrix}
 \xi_0 & \xi_1-i\xi_2\\
 \xi_1+i\xi_2 & \xi_0
 \end{pmatrix},\qquad
 \det g(\xi)=\xi_0^2-\xi_1^2-\xi_2^2.
\]
Thus \(g(\xi)\) has rank one on nonzero real null covectors and
rank two on real non-null covectors. The kernel and image identities from
Lemma~\ref{lem:commute} therefore apply and give \eqref{eq:twonull} for
\(b_{2,Z}\). For
\(\QQ=\QQ_{b_2}\) given by \(\QQ(u_1,u_2,v)=B_2^\mu(u_1,u_2)\partial_\mu v\),
the product rule reads
\begin{align*}
 (Z+C_Z)\QQ(u_1,u_2,v)
   ={}&\QQ(Zu_1,u_2,v)+\QQ(u_1,Zu_2,v)\\
      &{}+\QQ(u_1,u_2,Zv)+\QQ_{b_{2,Z}}(u_1,u_2,v).
\end{align*}
For \(F_3\) the identity is the same with no covector term, using
\(T_ZF_3\) minus the sum of the three terms with \(\Sigma\) applied
to one input. The resulting algebraic symbol obeys \eqref{eq:twonull}
by the same kernel--image argument. In the induction, move the term with the
full word on the differentiated factor to the left. Its principal matrices are
\(A^\mu(\psi)\), as in the original equation. Each remaining source has total
word length at most \(|I|\). A differentiated factor \(U_K\) also satisfies
\(|K|+1\le |I|\).

\smallskip\noindent
\emph{Pointwise estimates.}
Use \eqref{eq:XY} on \(\R^2\) and assume \(X\le k\) with
\(\varepsilon\le k\le1\). The two-dimensional
Klainerman--Sobolev inequality has \(p^{1/2}Q^{1/2}\) on
its left and at most two vector fields on its right~\cite[Sec.~2]{ZhangNoncompact}.
The two-dimensional inequality and the geometric identities from
Lemma~\ref{lem:decay} give \eqref{eq:twofull} and \eqref{eq:twoder} with \(k\)
in place of \(\varepsilon\). In the exterior they also give
\[
 |\tang U_I|\lesssim k p^{-3/2}Q^{-1/2},\qquad |I|\le N-3.
\]
In the interior \(Q\gtrsim p\), so the full spinor is bounded by
\(Ckp^{-1}\). This also bounds its incoming component there.
In the exterior, integrate the projected equation \eqref{eq:incoming} along
\((s,(c-s)\omega)\), \(c=t+r\).
For \(|I|\le N-4\), the initial value is bounded by
\(C\varepsilon (1+c)^{-1}\), the angular term by
\(Ck p^{-3/2}Q^{-1/2}\), the cubic derivative terms by
\(Ck^3p^{-3/2}Q^{-5/2}\), and the cubic algebraic terms by
\(Ck^3p^{-3/2}Q^{-3/2}\).
The \(Q^{-1/2}\) integral is \(O(p^{1/2})\). The other two integrals are
bounded independently of \(c\). This proves \eqref{eq:twopeel} with \(k\).
The same bound applies to \(P_-\partial_\mu U_K\) when
\(|K|+1\le N-4\).

\smallskip\noindent
\emph{Coefficient errors.}
The inner circle of radius \(\rho\) has length \(2\pi\rho\).
The current is bounded there, so the flux tends to zero as \(\rho\downarrow0\) on each bounded time interval.
The weighted current \eqref{eq:current} holds with
\(H_\omega(\psi)\) replaced by \(H_{2,\omega}(\psi,\psi)\) and
\(B^\mu(\partial_\mu\psi)\) replaced by
\[
 \partial_\mu B_2^\mu(\psi,\psi)=
 B_2^\mu(\partial_\mu\psi,\psi)+B_2^\mu(\psi,\partial_\mu\psi).
\]
For the flux pairing, split each spinor argument using the two projections to
get the bound
\(C h(|\psi_-||\psi||U_I|^2+|\psi|^2|P_-U_I||U_I|)\).
The first term has coefficient \(h|\psi_-||\psi|\), bounded by
\(Ck^2(1+t)^{-3/2}\). For the second
term use \(wP_-U_I\) and \(h/w\lesssim1\). The bound
\(\|\psi\|_\infty^2\lesssim k^2(1+t)^{-1}\) is square-integrable in \(t\).
In the interior, the coefficient divergence is \(O(k^2(1+t)^{-3})\). In the
exterior, split the derivative into \(L_\pm\) and \(\nabla_{\mathrm{tan}}\).
The products of \(\psi\) with the \(L_+\) or angular derivative are
\(O(k^2(1+t)^{-2})\).
Each coefficient term with \(L_-\psi\) contains \(H_{2,\omega}\).
The pairing with all four factors outgoing is zero by
\eqref{eq:twonull}. An incoming factor in the coefficient has
bound \(Ck(1+t)^{-1}\), whether it is \(P_-\psi\) or \(P_-L_-\psi\). The other coefficient
factor is bounded by \(Ck(1+t)^{-1/2}\), so their product is bounded by
\(Ck^2(1+t)^{-3/2}\).
If the good factor is \(P_-U_I\), use
\[
 \|w^{-1}|\psi|\,|\partial\psi|\|_\infty
       \lesssim k^2(1+t)^{-1}
\]
and the weighted flux. Thus the flux and coefficient divergence
errors are bounded by \(Ck^2(X^2+XY)\).

\smallskip\noindent
\emph{Commuted sources and closure.}
Each energy pairing has three input spinors and one test spinor. In the term with \(L_-\), the pairing with four outgoing factors vanishes.
Every remaining term from this splitting contains an incoming factor. At most one input can have word length
greater than \(m=\lfloor N/2\rfloor\), since the total word length is at most
\(N\). Use spatial \(L^2\) bounds for the test spinor and for the high input.
If all inputs are low, choose one of them for this bound. Use \(Y\) for the
spacetime norm when either of these two factors is weighted and incoming.
Bound the two other inputs pointwise.

If a normal term has a low good input, bound that input pointwise. If all
inputs are low, use the \(L^2\) bound for one of the other two. For a low
projected derivative use
\eqref{eq:twopeel} with one extra translation, since \(m+1\le N-4\).
The two pointwise factors then give \(Ck^2p^{-3/2}\). Time integration
with the two \(L^2_x\) bounds gives \(Ck^2X^2\).
If the available good factor is instead the high input or the
test spinor, place the weight \(w\) on that factor. When all inputs are low
and only the test spinor is good, put any one input in \(L^2\). The other two
factors, with the reciprocal
weight, give
\[
 Ck^2 p^{-1}Q^{-1+(1+\delta)/2}
      \lesssim k^2(1+t)^{-1} .
\]
If either pointwise factor has a final derivative, its estimate has one more
factor of \(Q^{-1}\).
The last time bound is in \(L^2_t\), so
Cauchy--Schwarz gives \(Ck^2XY\). For a differentiated factor in \(L^2\), use
\(X\), or use \(Y\) when the factor is projected and weighted. The order is
allowed because \(|K|+1\le N\).

Tangential terms require no projection. If the differentiated
input is high, the geometric bound in \eqref{eq:tan-geometry} gives
\[
 \|\tang U_K\|_{L^2(\mathcal E_t)}
    \lesssim (1+t)^{-1}\sum_{|J|\le1}\|Z^J U_K\|_2
    \lesssim (1+t)^{-1}X .
\]
The product of the two low inputs is bounded by \(Ck^2(1+t)^{-1}\).
If the differentiated input is low, bound it pointwise by \(Ckp^{-3/2}\).
Bound the other low input by \(Ckp^{-1/2}\). If all inputs are low, choose one
of the two
undifferentiated inputs for \(L^2_x\). Both estimates for the tangential terms
give \(Ck^2X^2\) after time integration. In the interior the two
pointwise factors are each \(O(k(1+t)^{-1})\), including a low
derivative, which yields the same bound. For the cubic algebraic sources, the all-outgoing pairing also
vanishes. Use the same two choices of norms as for the terms with
\(L_-\), now with undifferentiated inputs.
The sum of all source pairings is thus bounded by \(Ck^2(X^2+XY)\).

On any interval with \(X,Y\le k=M\varepsilon\), these estimates give
\(X^2+Y^2\le C_0\varepsilon^2+C_1k^2(X^2+Y^2)\), provided \(k\) is small enough for \(A^0\ge I_2/2\).
The pointwise bound and \(B_2^0(\psi,\psi)=O(|\psi|^2)\)
give this lower bound. For
\(\varepsilon=0\) the solution is zero by uniqueness. Otherwise choose
\(M\) so that the initial bound is strict and \(M^2>8C_0\).
Since \(Y=0\) at time zero, the bound starts on a short time interval
by continuity. When \(C_1M^2\varepsilon^2\le1/2\), bring the last term on the right
to the left. Then \(X^2+Y^2\le 2C_0\varepsilon^2<
M^2\varepsilon^2/4\). Continuity and the \(H^N\) continuation
criterion give global existence. For Schwartz data, use smooth compact cutoffs and the
uniform bounds to pass to the limit as in Section~\ref{sec:close}.

\smallskip\noindent
\emph{Compact data.}
Use \(E_{\mathrm{out}}\) from Section~\ref{sec:compact} with spatial
integration in \(\R^2\). The time derivative of this energy has a boundary integral over
\(r=t+R\). Its integrand has the free term \(-2|P_-\psi|^2\) and a
correction bounded by \(C|\psi|^4\). Bound the surface integral of \(|\psi|^4\) by
\(4\int_{r>t+R}|\psi|^3|\partial_r\psi|\dx\), using the radial integral of
\(\partial_r(r|\psi|^4)\). The last integral is bounded by
\(C(t)E_{\mathrm{out}}(t)\), since \(\psi,\partial\psi\) are bounded on finite
time intervals.
The volume terms have the same bound. Thus
\(E_{\mathrm{out}}'(t)\le C(t)E_{\mathrm{out}}(t)\). With
\(E_{\mathrm{out}}(0)=0\), Gronwall's inequality gives the support bound.
For sufficiently large \(t\) on \(|q|\le L\), the point at time zero
on the incoming ray has radius \(c=t+r>R\). The initial value there is
zero. As in Section~\ref{sec:compact}, the part of the ray where the
integrand can be nonzero has length at most \((R+L)/2\). All the
terms in the integrand there are \(O(\varepsilon p^{-3/2})\).
This gives the strip bound for large \(t\). For bounded \(t\),
\eqref{eq:twopeel} gives the bound after increasing the constant.
\end{proof}

\section*{Conflict of interest}
The authors declare no conflict of interest.

\section*{Acknowledgements}
The authors would like to express their sincere gratitude to Professors Ning-An Lai and Yi Zhou 
for initiating this research topic on quasilinear Dirac equations and for valuable discussions.
Yunlong Zang was partially supported by the National Natural
Science Foundation of China (Grant No.~12101543), the Natural Science Foundation
of Jiangsu Province of China (Grant No.~BK20210786), the Jiangsu Provincial
Double--Innovation Doctor Program (Grant No.~JSSCBS20211061), and the
\textquotedblleft Golden Phoenix of the Green City Yang Zhou\textquotedblright{}
program for excellent PhDs (Grant No.~YZLYJFJH2021YXBS073).

\section*{AI Declaration}
During the preparation of this manuscript, ChatGPT (OpenAI) was used to assist
with tedious computations on Algebraic classifications of projected null
conditions in Appendix B, English-language editing, manuscript organization,
literature searches, reference checks and LaTeX preparation. The authors have
reviewed and verified the final manuscript and take responsibility for its
accuracy, integrity and originality before submission. No AI was used to generate or modify original data or experimental images.

\appendix
% Keep the word "Appendix" in cross-references to sections and subsections.
\makeatletter
\def\p@section{Appendix\space}
\def\p@subsection{Appendix\space}
\makeatother

\section{Examples and characteristic interpretation}\label{sec:algebra-examples}

This appendix gives practical tests for the null conditions, explicit
quasilinear systems, and the characteristic interpretation of the
principal condition. We then establish the sharpness of the
three-dimensional polarized profile orders for a representative model.

\subsection{Algebraic tests and admissible coefficients}

For a three-dimensional covariant equation written with \(\gamma^\mu\), first pass
to Hamiltonian form by multiplication with the appropriate
constant multiple of \(\beta\). With \(c(\xi)=\gamma^\mu\xi_\mu\)
one has \(g(\xi)=\beta c(\xi)\). For a nonzero null covector,
\(c(\xi)^2=0\) and \(\ker c(\xi)=\im c(\xi)\), since both spaces
have complex dimension two. Thus if \(T(\xi;u)v\) denotes a
covariant derivative symbol, its Hamiltonian counterpart is
projected-null precisely when
\[
 c(\xi)T(\xi;u)v=0\qquad(u,v\in\ker c(\xi)).
\]
The harmless constant imaginary factor has no effect. An analogous
test holds for a covariant algebraic source.

The following mechanisms verify the Hamiltonian condition
in \eqref{eq:null}.
\begin{enumerate}
\item If \(M\) anticommutes with every \(\alpha^j\), then
\(P_+MP_+=0\). Consequently the scalar bilinear \(u^*Mv\)
vanishes on two outgoing spinors. This applies to \(M=\beta\)
and \(M=\beta\gamma^5\), since \(\gamma^5\) commutes with the
Hamiltonian spatial matrices. With any constant output spinor,
the corresponding bilinear source is full-output null. In particular
one may take
\(F(u,v)=(u^*\beta v)c+(u^*\beta\gamma^5v)d\) with fixed output
spinors \(c,d\in\C^4\), replacing it by its symmetric real-bilinear
representative if necessary. These
include the scalar and pseudoscalar semilinear null forms
discussed in~\cite{Tzvetkov,KatayamaKubo,LiZangIMRN}.
\item A bilinear Hamiltonian source of the form
\(F(u,v)=L(u)Mv\), symmetrized in its real arguments if desired,
is projected-null whenever \(L\) is a real-linear scalar
functional (real or complex valued) and \(M\) anticommutes with all
\(\alpha^j\). It need not vanish before projection. For example, with a real-linear
scalar functional \(\ell\), the source
\[
 F_*(u,v)=\tfrac12(\ell(u)\beta v+\ell(v)\beta u)
\]
is incoming on outgoing pairs and may be nonzero.
\item For any real-linear \(\mathcal B:\C^4\to\Herm(4)\),
\(B^\mu(z)=\mathcal B(\Gamma^\mu z)\) obeys
\(H_\omega(u)=2\mathcal B(P_-u)\).
For any real-linear matrix map \(C\), the Hermitian congruence
perturbation \(B^\mu(z)=C(z)\Gamma^\mu+\Gamma^\mu C(z)^*\) has
\(H_\omega(u)=2(C(u)P_-+P_-C(u)^*)\). Its action on an
outgoing test spinor lies in the incoming space. Sums of these
constructions are allowed, with no smallness restriction on the
fixed coefficient maps except through the data threshold.
Theorem~\ref{thm:classification} shows that sums of these two classes
exhaust the admissible three-dimensional Hermitian linear principal jets.
\end{enumerate}

\subsection{Relation to semilinear source ansatzes}
For comparison with Yang and Zang~\cite{YangZang}, consider the
covariant sources \(G_1(z)z+G_2(z)\gamma^5z\) in three dimensions
and \(W_0(z)z\) in two dimensions. Passing to Hamiltonian form gives, up to a constant imaginary
factor,
\[
 \beta\bigl(G_1(z)z+G_2(z)\gamma^5z\bigr),
 \qquad \beta W_0(z)z ,
\]
respectively. Here \(G_1,G_2\) are scalar homogeneous polynomials of degree one
in the real spinor coordinates, and \(W_0\) is a scalar homogeneous polynomial of degree two
in the corresponding real coordinates. For outgoing \(z\), both \(z\) and, in dimension
three, \(\gamma^5z\) are outgoing. Multiplication by \(\beta\)
sends them into the incoming space. Projection of these
Hamiltonian sources by \(P_+\) therefore gives zero. Real
polarization proves the multilinear source identities
in \eqref{eq:null} and \eqref{eq:twonull}. This observation
concerns the polynomial ansatz and does not assert inclusion of
nonsmooth nonlinearities or all other conclusions from the preprint.

\subsection{Explicit quasilinear models}\label{sec:explicit-models}

\emph{A three-dimensional model with variable characteristic speeds.}
In the standard Dirac representation let \(e=(1,0,0,0)^T\),
\(\ell(z)=\Ree(e^*z)\), and let \(\lambda,\kappa\) be real nonzero
constants. Set \(F=0\) and
\begin{equation}\label{eq:model}
 B^\mu(z)=\lambda\ell(\Gamma^\mu z)I+
             \kappa\delta^\mu_1\ell(z)\beta .
\end{equation}
Then
\begin{equation}\label{eq:model-null}
 H_\omega(u)=2\lambda\ell(P_-u)I-\kappa\omega_1\ell(u)\beta.
\end{equation}
The first term vanishes for outgoing \(u\), and \(P_+\beta P_+=0\)
eliminates the outgoing compression of the second term.
For \(\omega=(1,0,0)\) and \(u=P_+(\omega)e\), we have
\(\ell(u)=1/2\) and \(H_\omega(u)u=-(\kappa/2)\beta u\ne0\).
One may also take the above \(F_*\) with this \(\ell\) to obtain
\(F_*(u,u)=\tfrac12\beta u\ne0\).
Thus full-output cancellation is not necessary for either symbol.

Near zero \(A^0(z)=(1-\lambda\ell(z))I>0\).
The two frozen characteristic speeds in direction \(n\in\mathbb S^2\)
are
\begin{equation}\label{eq:speeds}
 v_\pm(z,n)=
 \frac{-\lambda\ell((\alpha\cdot n)z)
       \pm\sqrt{1+\kappa^2 n_1^2\ell(z)^2}}{1-\lambda\ell(z)}.
\end{equation}
To verify \eqref{eq:speeds}, note that the nonscalar part of
\(n_jA^j(z)\) is \(\alpha\cdot n-\kappa n_1\ell(z)\beta\).
Its square is \((1+\kappa^2n_1^2\ell(z)^2)\id\) and its trace
is zero, so the two eigenvalues have equal multiplicity.
The frozen characteristic equation is
\(\det(n_jA^j(z)-vA^0(z))=0\). Taking \(n=(1,0,0)\) and
\(z=se\) with \(s\in\R\), we have
\(\ell((\alpha\cdot n)z)=0\), hence
\[
 v_\pm(se,n)=\pm\frac{\sqrt{1+\kappa^2s^2}}{1-\lambda s},\qquad
 \left.\frac{d}{ds}v_\pm(se,n)\right|_{s=0}=\pm\lambda .
\]
Consequently the characteristic speeds genuinely depend on the state.
A locally invertible change of the spinor at fixed spacetime
coordinates multiplies the real-coordinate pencil on the right by
an invertible Jacobian, preserving the roots at corresponding states;
it cannot remove this state dependence. In an outgoing state
direction \(u\), however, the first variation of \(v_+\) at zero is
\(2\lambda\ell(P_-(n)u)=0\), consistent with the cancellation in
\eqref{eq:null}. We prove the general characteristic interpretation
in Proposition~\ref{prop:velocity-first-variation} below.

\medskip\noindent
\emph{Two-dimensional models.}
With the Pauli representation fixed in Section~\ref{sec:main}, take a real \(\lambda\ne0\). Consider
\begin{equation}\label{eq:twoexample}
 \partial_t\psi+
 \bigl(\alpha^1-\lambda(\psi^*\beta\psi)I_2\bigr)\partial_1\psi+
                    \alpha^2\partial_2\psi=0 .
\end{equation}
Here \(A^0=I_2\) and \(B_2^1(u_1,u_2)=\lambda\Ree(u_1^*\beta u_2)I_2\).
The other perturbations are zero. Since \(P_+\beta P_+=0\),
\(B_2^1(u_1,u_2)=0\) when both inputs are outgoing, which proves
the principal condition in \eqref{eq:twonull} for this model.
At the state \(z=s(1,0)^T\) with \(s\in\R\), the speeds in the first
coordinate direction are \(\pm 1-\lambda s^2\). The change in speed is
quadratic in \(s\). A constant phase rotation
\(\psi\mapsto e^{i\theta}\psi\) leaves the principal matrices fixed.
The cubic source \((\psi^*\beta\psi)M\psi\), for any constant matrix
\(M\), obeys the full-output condition and is multiplied by the
same phase as \(\psi\). Indeed \(z^*\beta z=0\) for outgoing \(z\),
and real polarization gives the full multilinear source identity.

A genuinely projected principal example
in dimension two is
\[
 B_2^1(u_1,u_2)=\lambda\ell(u_1)\ell(u_2)\beta,\qquad
 B_2^0=B_2^2=0,
\]
with nonzero real \(\lambda\) and
a nonzero real-linear functional \(\ell\). Its \(H_{2,\omega}\)
maps outgoing test inputs into the incoming space; the
unprojected output is nonzero if \(u_1=u_2=v\) is outgoing
and \(\omega_1\ell(v)\ne0\). For instance, take
\(\ell(z)=\Ree z_1\), \(\omega=(1,0)\), and
\(v=P_+(\omega)(1,0)^T\); then \(\ell(v)=1/2\) and
\(H_{2,\omega}(v,v)v=-(\lambda/4)\beta v\ne0\).
This differs from the full-output cancellation in \eqref{eq:twoexample} and illustrates why both
types of cubic derivative interactions fit Theorem~\ref{thm:two}.

\medskip\noindent
\emph{A smoothly symmetrizable model.}
In dimension three, with \(\ell(z)=\Ree(e^*z)\) as in \eqref{eq:model}, an example with a non-Hermitian \(\widetilde A^0\) is given by \(s=\ell(z)\), \(A^\mu(z)=\Gamma^\mu-\ell(\Gamma^\mu z)\beta\),
\(S(z)=e^{s\alpha^1}\), and \(\widetilde A^\mu=S^{-1}A^\mu\).
The product \(S\widetilde A^0=I-s\beta\) is positive near zero. The
original matrix satisfies
\[
 \widetilde A^0-(\widetilde A^0)^*
   =2s\sinh(s)\alpha^1\beta ,
\]
which is nonzero for real \(s\ne0\).

\subsection{Characteristic interpretation of the principal condition}

The three-dimensional model suggests that the cancellation concerns the
first variation of a characteristic branch in its own polarized
state directions, not the variation in arbitrary directions.

\begin{proposition}\label{prop:velocity-first-variation}
Let \(B^\mu\) be real-linear and Hermitian. Fix \(n\in\mathbb S^2\)
and a state direction \(u\). Consider the frozen pencil at \(z=su\) for real \(s\) near zero.
The two roots near \(+1\) have expansions \(1+s\lambda_j+O(s^2)\),
as an unordered pair with multiplicity, where the \(\lambda_j\) are
the eigenvalues of
\[
 \left.P_+(n)H_n(u)P_+(n)\right|_{\im P_+(n)} .
\]
The two roots near \(-1\) have expansions \(-1+s\lambda_j+O(s^2)\), with
\(\lambda_j\) the eigenvalues of
\[
 -\left.P_-(n)H_{-n}(u)P_-(n)\right|_{\im P_-(n)} .
\]
The matching between the roots and the slopes may depend on \(s\).
The principal condition in \eqref{eq:null} holds if and only if both
of the following hold in every direction \(n\). The slopes at \(+1\)
are zero for \(u\in\im P_+(n)\), and those at \(-1\) are zero for
\(u\in\im P_-(n)\).
\end{proposition}
\begin{proof}
Put \(A_n=n_j A^j\). For small \(|s|\), \(A^0(su)=I-sB^0(u)\) is
positive definite. The generalized eigenvalues are then the eigenvalues of
the Hermitian matrix
\begin{align*}
 (A^0(su))^{-1/2}A_n(su)(A^0(su))^{-1/2}
     &=\alpha\cdot n+sD_n(u)+O(s^2),\\
 D_n(u)&=\tfrac12\{B^0(u),\alpha\cdot n\}-n_j B^j(u).
\end{align*}
Use the two eigenspaces of \(\alpha\cdot n\) as blocks and write
\(D_{+-}=P_+D_n(u)P_-\). Choose the skew-Hermitian matrix \(K\) with
zero diagonal blocks and with \(K_{+-}=-D_{+-}/2\),
\(K_{-+}=D_{+-}^*/2\). Conjugation in the order
\(e^{-sK}(\cdot)e^{sK}\) adds \([\alpha\cdot n,K]\) to the linear
coefficient, so both off-diagonal blocks at order \(s\) vanish.
The two diagonal blocks of \(D_n(u)\) give the matrices in the
statement. Weyl's eigenvalue inequality bounds the change in each root
due to the remaining \(O(s^2)\) error. This gives both expansions. A Hermitian matrix is zero if and only if all its eigenvalues
are zero.
Finally \(P_-(n)=P_+(-n)\), so the negative-branch condition is
the positive-branch condition at \(-n\).
\end{proof}

\subsection{Sharpness of the polarized profiles}\label{sec:profile-sharpness}

We prove Corollary~\ref{cor:sharp} using the model \eqref{eq:model}
with \(e,\ell,\kappa\) as above. In this model the principal contribution
in \eqref{eq:in-integral} is
\(-\kappa\omega_1\ell(a)\beta\partial_\sigma a\), which is incoming
because \(\beta\) anticommutes with \(\alpha\cdot\omega\).

\begin{proof}[Proof of Corollary~\ref{cor:sharp}]
Take a real \(g\in C_c^\infty((-R,R))\) and a constant spinor \(c_0\).
The radial scalar wave
\[
 \varphi(t,r)=\frac{g(t-r)-g(t+r)}{r}
\]
extends smoothly at \(r=0\) because it equals
\(-\int_{-1}^1 g'(t+sr)\,ds\), a smooth even function of \(r\). Set \(\psi_{\mathrm{lin}}=(\partial_t-\alpha\cdot\nabla)(\varphi c_0)\).
By the Clifford relations, applying \(\D\) gives
\((\partial_t^2-\Delta)(\varphi c_0)=0\). The initial spinor is smooth
and supported in \(\{r\le R\}\).
Along each fixed outgoing ray and for sufficiently large \(r\),
\[
 \psi_{\mathrm{lin}}(r+q,r\omega)
  =2r^{-1}g'(q)P_+c_0+r^{-2}g(q)(\alpha\cdot\omega)c_0 .
\]
Its profiles are \(a_{\mathrm{lin}}=2g'P_+c_0\) and
\(d_{\mathrm{lin}}=-gP_-c_0\). For the free equation, \eqref{eq:in-integral} has only the angular
term. Since \(P_-\alpha^j\nabla^{\mathbb S^2}_jP_+c_0=P_-c_0\),
that integral is \(-g(q)P_-c_0\), in agreement with the free profile.

Now take \(f_\rho=\rho\psi_{\mathrm{lin}}(0)\) in \eqref{eq:model}, with
\(\rho>0\). Write \(a_\rho,d_\rho\) for the two profiles of its solution. For
fixed \(t_*>0\) the free Duhamel formula and the Sobolev product bound give
\[
 \sup_{0\le t\le t_*}\|\psi_\rho(t)-\rho\psi_{\mathrm{lin}}(t)\|_{H^{N-1}}
 \le C_{t_*}\rho^2 .
\]
Indeed, Theorem~\ref{thm:main} bounds \(\|\psi_\rho(t)\|_{H^N}\) by
\(C\rho\). Solving for \(\partial_t\psi_\rho\) with the positive time
matrix bounds this derivative in \(H^{N-1}\) by \(C\rho\), so the
free forcing \(B^\mu(\psi_\rho)\partial_\mu\psi_\rho\) has
\(H^{N-1}\) norm \(O(\rho^2)\). Fix \(r_*>1+L\) large enough for
\eqref{eq:out-profile} and \eqref{eq:in-profile}, and take \(t_*=r_*+L\). The last Sobolev bound controls the field and its first spatial
derivatives on \(r=r_*\). The free equation for the difference,
with forcing \(B^\mu(\psi_\rho)\partial_\mu\psi_\rho\), gives
\(\|\partial_t(\psi_\rho-\rho\psi_{\rm lin})\|_{H^{N-2}}\lesssim_{t_*}\rho^2\).
Thus on the fixed strip at \(r=r_*\), the two scaled fields differ
from the scaled free fields of amplitude \(\rho\) by
\(O_{r_*,L}(\rho^2)\) in the norms used below.
For pairs of profiles on the fixed strip, use the sum of the outgoing \(C^1\)
norm and the incoming \(C^0\) norm.
The estimates \eqref{eq:out-profile} and \eqref{eq:in-profile}
for \(\psi_\rho\) have constants independent of \(\rho\) for
small \(\rho\), since \(\varepsilon(f_\rho)=\rho\varepsilon(f_1)\).
The corresponding scaled free fields at \(r_*\) differ from
their profiles by \(O_{R,L}(r_*^{-1})\) in these norms. It follows that
\[
 \limsup_{\rho\downarrow0}
     \left\| (a_\rho,d_\rho)/\rho-(a_{\mathrm{lin}},d_{\mathrm{lin}})\right\|
       _{C^1\times C^0}
      \le C_{R,L}/r_* .
\]
The constant in the fixed-time estimate may depend on \(r_*\). The right
side of the last display tends to zero as \(r_*\to\infty\).
Thus \((a_\rho,d_\rho)/\rho\) converges in \(C^1\times C^0\) to
\((a_{\mathrm{lin}},d_{\mathrm{lin}})\) as \(\rho\downarrow0\). Choose \(q_0\) with \(g(q_0)g'(q_0)\ne0\),
\(c_0=e\), and \(\omega_0=(1,0,0)\). Both nonlinear profiles are then
nonzero for all sufficiently small positive \(\rho\).

Define the angular part for \(q\ge -R\) by
\[
 d_{\mathrm{ang}}[a](q,\omega)=-\tfrac12\int_{-R}^q
 P_-(\omega)\alpha^j\nabla^{\mathbb S^2}_j a(\sigma,\omega)\,d\sigma.
\]
In \eqref{eq:in-integral}, the model has \(F=0\) and
\(\ell(P_-a_\rho)=0\). The only term after subtracting
\(d_{\mathrm{ang}}[a_\rho]\) comes from the \(\beta\) term in
\eqref{eq:model}. The \(C^1\) limit just proved gives
\[
 \lim_{\rho\downarrow0}\rho^{-2}\bigl(d_\rho-d_{\mathrm{ang}}[a_\rho]\bigr)
   =-\kappa\omega_1(g'(q))^2\ell(P_+c_0)\beta P_+c_0 .
\]
This follows by inserting \(a_{\mathrm{lin}}=2g'P_+c_0\) and using
\(\int_{-R}^q g'g''\,d\sigma=(g'(q))^2/2\), since \(g'(-R)=0\). The right-hand side is nonzero at
\((q_0,\omega_0)\).
\end{proof}

\section{Algebraic classification of the projected null condition}
\label{sec:classification}

We classify the real-linear Hermitian principal perturbations that
satisfy \eqref{eq:null}. The maps can act differently on different spinor components.

\begin{theorem}\label{thm:classification}
The real vector space of tuples \(B=(B^\mu)_{\mu=0}^3\) with
real-linear maps \(B^\mu:\C^4\to\Herm(4)\) that satisfy the principal
condition in \eqref{eq:null} has dimension \(328\). Its elements are
precisely the maps
\begin{equation}\label{eq:classification}
 B^\mu(z)=\mathcal B(\Gamma^\mu z)
          +C(z)\Gamma^\mu+\Gamma^\mu C(z)^* ,
\end{equation}
where \(\mathcal B:\C^4\to\Herm(4)\) and
\(C:\C^4\to\mathbb C^{4\times4}\) are real-linear.
The first term in \eqref{eq:classification} gives the factorized subspace of
dimension \(128\). The last two terms give the congruence subspace of
dimension \(240\). Their intersection has dimension \(40\).
\end{theorem}

\begin{proof}
Every term in \eqref{eq:classification} satisfies the projected condition.
For the factorized term, \(H_\omega(u)=2\mathcal B(P_-u)\).
For the congruence term,
\[
 H_\omega(u)=2\bigl(C(u)P_-+P_-C(u)^*\bigr).
\]
The congruence term has zero compression to \(\im P_+\) for every \(u\).
We now count the dimension of the space that satisfies the projected
condition and the dimension of the sum of the two subspaces.

\smallskip\noindent
\emph{Complex-linear reduction.}
Write \(B^\mu(z)=L^\mu(z)+L^\mu(z)^*\) with \(L^\mu\) complex-linear.
This is a bijection of real vector spaces. The complex-linear part
is fixed by \(2L^\mu(z)=B^\mu(z)-iB^\mu(iz)\).
For outgoing \(u\), the projection condition holds at both \(u\)
and \(iu\). Under this change the complex-linear part is multiplied
by \(i\) and its adjoint by \(-i\). Adding and subtracting the
two conditions gives the projected condition on \(L\). The space of \(L\) has complex dimension \(256\)
before imposing the condition.

Use a constant unitary basis in which
\(\alpha^j=\operatorname{diag}(\sigma_j,-\sigma_j)\), with
\(\sigma_j\) the Pauli matrices. To obtain this basis, let \(J=-i\alpha^1\alpha^2\alpha^3\).
This Hermitian involution commutes with the \(\alpha^j\) and
anticommutes with \(\beta\). Its two eigenspaces therefore have
dimension two. In the \(+1\) space choose a unit vector \(e\) with
\(\alpha^3e=e\), which is possible since \(\alpha^1\) exchanges the two
eigenspaces of \(\alpha^3\) there. In the basis \(e,\alpha^1 e\)
the three matrices are \(\sigma_1,\sigma_2,\sigma_3\), since
\(\alpha^2=i\alpha^1\alpha^3\) on this space. Applying \(\beta\) to
both basis vectors gives the second block with the opposite signs. Rotations act in both Weyl blocks by
the fundamental spin-\(\tfrac12\) representation of \(\mathrm{SU}(2)\).
Label an input block by \(\eta\in\{+1,-1\}\), the row block by \(\theta\),
and the column block by \(\zeta\). Each sign triple gives \(32\) complex coefficients, from four
principal matrices, two input components, and four matrix entries.
Choose the input and the two test spinors in their specified blocks.
This gives separate linear conditions on each of the eight blocks.

\smallskip\noindent
\emph{Rank of the constraint for each sign triple.}
At \(n=(0,0,1)\), the tensor that tests the condition has four factors.
The null covector has weight zero under rotations about \(n\).
The input, dual row, and column factors have weights
\(\eta/2,-\theta/2,\zeta/2\). The tensor therefore has weight
\(m=(\eta-\theta+\zeta)/2\).
Rotating \(n\) rotates the null covector and the outgoing line in
each block. Each outgoing line is one-dimensional, so all tests
in the new direction are multiples of the rotated tensor.
The rank of the constraint is the dimension of the span of these tensors.

Write \(V_j\) for the irreducible spin-\(j\) representation.
The covector factor belongs to \(V_0\oplus V_1\) and has nonzero scalar
and weight-zero vector parts. The remaining three factors, using
\(V_{1/2}^*\simeq V_{1/2}\), are a single tensor product of weight
basis vectors of \(V_{1/2}\). Possible spin values in the full
tensor product are \(1/2,3/2,5/2\).
In the spin-\(j\) isotypic summand, the projection of this tensor is one
weight vector tensored with one multiplicity vector. This follows because
each weight space in \(V_j\) is one-dimensional. If the projection is
nonzero, its rotations span one copy of \(V_j\). The rotation Casimir
separates the summands for different spins.

For the scalar covector factor, the symmetric part of the three-spinor
tensor is nonzero. This gives the spin-\(3/2\) projection. When \(|m|=1/2\), the three-spinor tensor with this scalar covector
factor also has a nonzero spin-\(1/2\) projection. In this case the
three weight vectors include both signs, so their product has a
nonzero projection onto the orthogonal complement of the symmetric
subspace. That complement contains only spin \(1/2\).
For spin \(5/2\), write the covector's vector factor as an element
of \(V_1=\operatorname{Sym}^2 V_{1/2}\).
Its weight-zero vector is the symmetric product of the two opposite
spin basis vectors. Symmetrizing these two vectors together with
the other three spin factors gives a nonzero spin-\(5/2\) projection.
Thus the rank is \(2+4+6=12\) when \(|m|=1/2\), and \(4+6=10\) when
\(|m|=3/2\). There are six triples of the first kind and two of the
second. The null space has complex dimension
\[
 256-6\cdot12-2\cdot10=164.
\]

\smallskip\noindent
\emph{Dimension of the sum of the two subspaces.}
For \(L\) we use the two subspaces given by
\(L^\mu(z)=\mathcal L(\Gamma^\mu z)\) and
\(L^\mu(z)=P(z)\Gamma^\mu+\Gamma^\mu Q(z)\), with the maps complex-linear.
The factorized subspace has complex dimension \(64\) because
\(L^0=\mathcal L\). The congruence formula has \(128\) complex
parameters. Its kernel consists of \(Q=-P\) with \(P(z)\) commuting
with all three \(\alpha^j\). Such a matrix is block diagonal, since
\(\alpha^1\alpha^2\alpha^3\) has eigenvalues \(i\) and \(-i\) on
the two Weyl blocks. In each block, the commutant of the Pauli matrices
consists of scalar matrices. Thus \(P\) has two scalar components, each a complex-linear
functional of \(z\in\C^4\). The kernel has dimension \(8\)
and the congruence subspace has dimension \(120\).

We now bound the complex dimension of the intersection by \(20\). Fix a Weyl sign triple and denote
the corresponding block of \(\mathcal L\) by \(D\). Taking \(\mu=0\)
gives \(D=P+Q\), and the spatial equations become
\begin{equation}\label{eq:block-classification}
 \eta D(\sigma_j u)=\theta\sigma_jD(u)
                     +\zeta P(u)\sigma_j-\theta\sigma_jP(u).
\end{equation}
Both \(D\) and \(P\) transform in the space of linear maps
\(\C^2\to\mathbb C^{2\times2}\). Under rotations this space is
\(V_{3/2}\oplus V_{1/2}\oplus V_{1/2}\).
Rotations preserve the solution space of \eqref{eq:block-classification}
and commute with the projection \((D,P)\mapsto D\).
In the solution space, take the orthogonal complement of the projection
kernel using a rotation-invariant inner product. The restriction of the
projection to that complement is a bijection onto the space of possible
\(D\). Its inverse commutes with rotations. Thus each highest-weight
vector \(D\) comes from a highest-weight pair \((D,P)\).

Put \(\sigma_+=(\sigma_1+i\sigma_2)/2\) and
\(\sigma_-=(\sigma_1-i\sigma_2)/2\).
A spin-\(3/2\) highest-weight vector for \(D\) has the form
\(D(u)=d\,u_2\sigma_+\), and \(P\) has the same form with its own coefficient.
With \(\sigma_-\) and \(u=(1,0)^T\), equation
\eqref{eq:block-classification} forces \(d=0\).
For spin \(1/2\), the two independent highest-weight maps are
\(u_2 I\) and \(u_2\sigma_3-2u_1\sigma_+\).
Both maps have weight \(1/2\) and are killed by the raising operator
\(D\mapsto(u\mapsto[\sigma_+,D(u)]-D(\sigma_+u))\). Write \(x,y\) for the coefficients of
\(D\) in this basis, and \(p_0,p_1\) for those of \(P\).
Testing \eqref{eq:block-classification} at \(u=(1,0)^T\)
with \(\sigma_3,\sigma_-\) yields, in particular,
\[
 (\eta-\theta)y+(\theta+\zeta)p_1=0,
 \qquad \eta(x+y)+2\zeta p_1=0 .
\]
If \(\theta=\zeta\), elimination gives \(x+(\theta/\eta)y=0\).
If \(\theta=-\zeta\) and \(\eta\ne\theta\), the first equation gives \(y=0\).
In either case the space of spin-\(1/2\) highest-weight maps \(D\)
has dimension at most one. The corresponding space of all maps
\(D\) in the block has dimension at most \(2\).
The remaining two triples have \(\theta=-\zeta\) and
\(\eta=\theta\). In these blocks there can be two copies of
spin \(1/2\), so the dimension is at most \(4\).
Together the intersection has dimension at most \(6\cdot2+2\cdot4=20\).

The sum has dimension at least \(64+120-20=164\). It is a subspace
of the null space, which has dimension \(164\). Hence it equals the
null space and the intersection has dimension \(64+120-164=20\).
To return to Hermitian matrices, use
\(\mathcal B(z)=\mathcal L(z)+\mathcal L(z)^*\) and
\(C(z)=P(z)+Q(z)^*\), and double the complex dimensions.
\end{proof}

Table~\ref{tab:weyl-ranks} lists the ranks block by block. 
\ref{sec:rank-check} defines the matrices and derives their ranks. The last two columns are complex
dimensions before realification.
\begin{table}[htbp]
\centering
\begin{tabular}{@{}cccccc@{}}
\toprule
\((\eta,\theta,\zeta)\) & \(\operatorname{rank} A\) &
\(\operatorname{rank} M\) & \(\operatorname{rank} M_P\) &
\(\dim_\C\ker A\) & \(\dim_\C(\mathrm{intersection})\) \\
\midrule
\((+,+,+)\)&12&12&6&20&2\\
\((+,+,-)\)&12&12&8&20&4\\
\((+,-,+)\)&10&14&8&22&2\\
\((+,-,-)\)&12&12&6&20&2\\
\((-,+,+)\)&12&12&6&20&2\\
\((-,+,-)\)&10&14&8&22&2\\
\((-,-,+)\)&12&12&8&20&4\\
\((-,-,-)\)&12&12&6&20&2\\
\midrule
Total &92&100&56&164&20\\
\bottomrule
\end{tabular}
\caption{Projected-null constraints and intersection ranks by Weyl block.}
\label{tab:weyl-ranks}
\end{table}

The matrix \(I+C(z)\) is invertible for small \(|z|\). Congruence of the
frozen principal pencil on the left by this matrix and on the right by
its adjoint preserves the roots and cancels the linear congruence
term up to terms quadratic in the state. This is an algebraic change
of the pencil at a frozen state, not a claim that the nonlinear PDE
is equivalent by an integrable change of spinor variable. The slopes in Proposition~\ref{prop:velocity-first-variation} depend only
on the linear term. After multiplying the pencil, that term comes from
the factorized part of \eqref{eq:classification}. The congruence term can still contribute to
the incoming radiation profile. In \eqref{eq:model}, it is realized by
\(C(z)=\frac{\kappa}{2}\ell(z)\beta\alpha^1\), and the term it contributes
in \eqref{eq:in-integral} equals
\(-\kappa\omega_1\ell(a)\beta\partial_q a\).

\begin{corollary}\label{cor:twelve}
Let \(B^\mu\colon\C^4\to\Herm(4)\) be real-linear for \(0\le\mu\le3\).
For \(z=a+ib\) with \(a,b\in\R\), put
\[
 n(z)=\frac{(2a,2b,1-|z|^2)}{1+|z|^2}.
\]
Define
\[
 \begin{aligned}
 E_1&=\{-1,-i,-1+i,2,2i,1+2i\},\\
 E_2&=\{0,1,i,1+i\},\qquad E_3=\{-1-i,2-i\}.
 \end{aligned}
\]
The principal condition in \eqref{eq:null} holds on \(\mathbb S^2\)
if and only if
\[
 P_+(\omega)H_\omega(u)P_+(\omega)=0
 \quad\text{for all }u\in\im P_+(\omega)
\]
in the twelve rational directions \(\omega=n(z)\) with
\(z\in E_1\cup E_2\cup E_3\).
No smaller fixed set of directions suffices for this class of coefficients.
\end{corollary}

\begin{proof}
Assume the twelve tests hold. The reduction from \(B\) to \(L\)
in Theorem~\ref{thm:classification} uses only \(u\) and \(iu\) at the
same direction. Fix a Weyl block triple \((\eta,\theta,\zeta)\).
At \(n(z)\) the outgoing lines in the two blocks are spanned by
\(s_+=(1,z)^T\) and \(s_-=(-\bar z,1)^T\), respectively.
Write \(L^\mu_{\theta\zeta}(u)\) for the row-\(\theta\),
column-\(\zeta\) block with \(u\) in the \(\eta\) input block.
Clearing the denominator in the null covector gives the scalar test
\[
 \xi'_\mu s_\theta^*L^\mu_{\theta\zeta}(s_\eta)s_\zeta=0,\qquad
 \xi'=(1+|z|^2,-2a,-2b,|z|^2-1).
\]
Its left side is a linear combination of
\[
 \xi'_\mu (s_\eta)_k\,\overline{(s_\theta)_r}\,(s_\zeta)_c
 \qquad (0\le\mu\le3,\ 1\le k,r,c\le2).
\]
Replace \(\bar z\) by an independent variable \(w\).
Each component of \(\xi'\) has degree at most one in each variable.
Let \(\nu\) count the vectors among \(s_\eta,\overline{s_\theta},s_\zeta\)
that depend on \(z\). The other \(3-\nu\) depend on \(w\).
The resulting polynomial \(P(z,w)\) satisfies
\[
 \deg_z P\le 1+\nu,\qquad \deg_w P\le 4-\nu,\qquad
 P(z,\bar z)=0\quad(z\in E_1\cup E_2\cup E_3).
\]

The sets \(E_1,E_2,E_3\) lie on circles with center \(c_0=(1+i)/2\)
and squared radii \(5/2,1/2,9/2\), respectively.
Write \(x=z-c_0\), \(y=w-\bar c_0\).
Suppose \(Q(x,y)\) has degrees at most \(p,q\) in \(x,y\).
On \(y=\bar x\) with \(|x|^2=h>0\), we have \(y=h/x\).
If \(Q(x,\bar x)\) vanishes at more than \(p+q\) points of this circle,
then \(x^q Q(x,h/x)\) vanishes identically, since it has degree at most
\(p+q\). Hence \(xy-h\) divides \(Q\). To see this, reduce each
monomial modulo \(xy-h\). Only a constant and pure powers of \(x\)
or \(y\) remain. Substitution of \(y=h/x\) gives distinct Laurent
powers of \(x\), so every remaining coefficient is zero.

Apply this argument to \(P(x+c_0,y+\bar c_0)\). The six points of
\(E_1\) give the factor \(xy-5/2\), since the degree bounds sum to
five. Division lowers both bounds by one. The quotient still vanishes
at the shifted points from \(E_2\) and \(E_3\), since the radii differ.
The bounds now sum to three, so the four points of \(E_2\) give the
factor \(xy-1/2\). After both divisions the bounds are
\(\nu-1\) and \(2-\nu\). A nonzero quotient would require
\(\nu=1\) or \(2\) and would have degree at most one in \(y\) alone
or \(x\) alone. It vanishes at the two distinct shifted points from
\(E_3\), which is impossible. Thus \(P=0\) in every block.
Continuity gives the condition at the omitted pole. The converse
follows by restriction.

The ambient real dimension is \(4\cdot8\cdot16=512\).
By Theorem~\ref{thm:classification}, the principal condition has
codimension \(512-328=184\). At a fixed direction, choose an
orthonormal basis \(u_1,u_2\) of \(\im P_+\). By real linearity it suffices to
test \(u_1,iu_1,u_2,iu_2\). In this basis each compressed matrix is
Hermitian of size \(2\times2\) and has four real coordinates.
Thus one direction gives at most sixteen real linear conditions,
and eleven give at most \(176<184\). Consequently, no fixed set of fewer than twelve directions
can characterize the principal condition.

In the standard Dirac representation the tests can be written
without choosing an orthonormal basis. Set
\[
 U=\begin{pmatrix} I_2\\ \sigma\cdot\omega\end{pmatrix}
   =(u_1\ \ u_2).
\]
Since \((\sigma\cdot\omega)^2=I_2\), the columns span \(\im P_+(\omega)\).
For each of the twelve directions, check \(U^*H_\omega(u)U=0\)
for \(u=u_1,iu_1,u_2,iu_2\).
\end{proof}

\section{Exact matrices for the Weyl-block ranks}\label{sec:rank-check}

For a fixed \((\eta,\theta,\zeta)\), use real stereographic parameters
\(a,b\), set \(D_*=1+a^2+b^2\), and write
\[
 n=D_*^{-1}(2a,2b,1-a^2-b^2),\qquad
 s_+=\binom{1}{a+ib},\quad s_-=\binom{-a+ib}{1}.
\]
Direct substitution gives
\((\sigma\cdot n)s_\eta=\eta s_\eta\). Thus \(s_\eta\) spans the
outgoing line in the sign-\(\eta\) Weyl block. After clearing the
positive denominator of the null covector, let
\(\xi'=D_*(1,-n)=(D_*,-2a,-2b,a^2+b^2-1)\).
Use columns \((\mu,k,r,c)\) with \(0\le\mu\le3\) and
\(1\le k,r,c\le2\), and rows \((i,j)\) with \(i,j\ge0\) and
\(i+j\le5\). The \(21\times32\) matrix is
\[
 A_{(i,j),(\mu,k,r,c)}
   =[a^ib^j]\,\xi'_\mu\,(s_\eta)_k\,
          \overline{(s_\theta)_r}\,(s_\zeta)_c .
\]
The notation \([a^ib^j]\) means the coefficient of \(a^ib^j\) in the
polynomial to its right. Each entry of \(A\) is a Gaussian integer. The polynomial used
to form a column has total degree at most five, so the listed rows
include all its coefficients. Let \(v_L\) be the vector of the \(32\) complex coefficients of
\(L\) in this block. Then \(Av_L\) gives the coefficients of the scalar
test polynomial. The chart covers a dense subset of \(\mathbb S^2\).
Thus the principal condition holds on the whole sphere if and only
if \(Av_L=0\) in each of the eight blocks.

For the intersection use the same ordered basis \(u_kE_{rc}\) of
linear maps \(\C^2\to\C^{2\times2}\) in the two blocks of columns
\(M_D,M_P\). Here \(E_{rc}\) is a matrix unit and \(e_1,e_2\) are the
coordinate spinors. For each \(j=1,2,3\) and \(u=e_1,e_2\), use the four
entries of each output as one row block. The two maps below give the columns
of the \(24\times16\) matrix \(M=[M_D\ M_P]\).
\[
 \begin{aligned}
 M_D[D](j,u)&=\eta D(\sigma_j u)-\theta\sigma_jD(u),\\
 M_P[P](j,u)&=\theta\sigma_jP(u)-\zeta P(u)\sigma_j .
 \end{aligned}
\]
By \eqref{eq:block-classification}, the intersection in this Weyl block is the
set of \(D\) components of pairs in \(\ker M\). The kernel of this projection consists of pairs \((0,P)\) with
\(M_P[P]=0\). The intersection dimension is
\(\dim\ker M-\dim\ker M_P\), which equals
\(8-\operatorname{rank}M+\operatorname{rank}M_P\).

The rank of \(A\) is the dimension of the span of its column
polynomials. Use \(z,w,\nu\) from the proof of Corollary~\ref{cor:twelve}.
The four components of \(\xi'\) span the same space as \(1,z,w,zw\).
Each spinor factor supplies either \(1,z\) or \(1,w\), up to signs.
The span of the column polynomials therefore has the basis \(z^k w^\ell\)
with \(0\le k\le 1+\nu\) and \(0\le\ell\le 4-\nu\).
The change from \(a,b\) to \(z,w\) is invertible over \(\C\).
Hence \(\operatorname{rank}A=(2+\nu)(5-\nu)\).

Let \(P\in\ker M_P\). If \(\theta=\zeta\), each \(P(u)\) commutes
with all three Pauli matrices and is therefore scalar. This leaves
two complex parameters. If \(\theta=-\zeta\), each \(P(u)\)
anticommutes with all three matrices and hence with their product
\(iI\), so \(P(u)=0\). Thus \(\operatorname{rank}M_P\) is six in
the first case and eight in the second.
The eight upper bounds on the intersection dimensions in the proof
of Theorem~\ref{thm:classification} sum to the dimension of the
intersection. Each bound is therefore attained. The dimension formula
above now gives \(\operatorname{rank}M\) in every row of
Table~\ref{tab:weyl-ranks}.

\end{document}